\documentclass[11pt, reqno]{amsart}
\usepackage{latexsym, amsmath, amssymb, amsthm, mathtools}
\usepackage{cases, verbatim}
\usepackage[active]{srcltx}
\usepackage{esint}
\usepackage[colorlinks]{hyperref}
\usepackage{hypernat}
\usepackage{xcolor}
\usepackage{float}
\usepackage{cancel}
\usepackage{subcaption}
\usepackage[T1]{fontenc}
\usepackage{lmodern}
\hypersetup{
    unicode=false,          
    pdftoolbar=true,        
    pdfmenubar=true,        
    pdffitwindow=false,     
    colorlinks=false,       
    linkcolor=red,          
    linkbordercolor=red,
    citecolor=green,        
    citebordercolor=green,
    filecolor=magenta,      
    urlcolor=cyan,           
   urlbordercolor={1 1 1}  
}

\usepackage[margin=1.5in]{geometry}

\newtheorem{thm}{Theorem}
\newtheorem{lem}[thm]{Lemma}
\newtheorem{prop}[thm]{Proposition}
\newtheorem{cor}[thm]{Corollary}

\theoremstyle{remark}
\newtheorem{rmk}[thm]{Remark}

\theoremstyle{definition}
\newtheorem{defi}[thm]{Definition}
\newtheorem{example}[thm]{Example}

\numberwithin{thm}{section}
\numberwithin{equation}{section}

\def\R{{\mathbb R}}
\def\X{{\mathbf X}}
\def\C{{\mathcal C}}

\def\lipl{{\rm Lip_{loc}\,}}
\def\lip{{\rm Lip\,}}

\title[Local equivalence of solutions]{Local equivalence of solutions to
time-dependent Hamilton-Jacobi equations in metric spaces}

\author{Made Benny Prasetya Wiranata}
\address{Geometric Partial Differential Equations Unit, Okinawa Institute
of Science and Technology Graduate University, Okinawa 904-0495, Japan and \newline
Faculty of Mathematics and Natural Sciences, Universitas Gadjah Mada, Indonesia}
\email{made.wiranata@oist.jp}

\date{}

\begin{document}

\begin{abstract}
In recent years, several notions of generalized solutions have been developed to study time-dependent Hamilton-Jacobi equations on metric spaces. For a class of initial-value problems, these approaches yield the same solution via a common optimal-control formula. This raises the question of whether these formulations also characterize the same solutions when no initial data are prescribed. On complete geodesic spaces, we establish a local equivalence result for local curve-based viscosity solutions, slope-based viscosity solutions, and Monge solutions in a class of bounded locally Lipschitz functions. The result applies both to eikonal-type Hamiltonians and to a class of convex superlinear Hamiltonians.
\end{abstract}



\maketitle


\section{Introduction}


\subsection{Background and motivation}\label{subsec:background}

In this paper, we compare several known notions of solution and establish their local equivalence for the time-dependent Hamilton-Jacobi equation
\begin{equation}\label{eq:radial-HJ}
 \partial_t u + H(x,|\nabla u|) = f(x,t)
 \qquad\text{in } \X\times(0,T),
\end{equation}
where $(\X,d)$ is a complete geodesic space, $T>0$, and the given functions
$H\colon\X\times[0,\infty)\to\R$ and $f\colon\X\times(0,T)\to\R$ are continuous. We refer to $H(x,p)-f(x,t)$ as the Hamiltonian of \eqref{eq:radial-HJ}.

When $\X=\R^n$, the theory of viscosity solutions allows us to study first-order Hamilton-Jacobi equations, including \eqref{eq:radial-HJ}, in the class of continuous functions; see \cite{CrLi}. This formulation is based on the maximum principle and uses $C^1$ test functions to define upper semicontinuous subsolutions and lower semicontinuous supersolutions \cite{CIL}. In this setting, a continuous function is a viscosity solution precisely when it is both a subsolution and a supersolution, and the comparison principle yields uniqueness for a broad class of Cauchy problems. We refer the reader to \cite{CIL,KoBook} for
further details on viscosity solutions.

The interest in extending viscosity theory beyond the Euclidean setting comes from problems in optimal transport and mean-field games for which Hamilton--Jacobi equations are naturally posed on metric spaces \cite{GMS,GNT,GaS2}. Such equations also arise in models of traffic flow on road networks \cite{IMZ}. In each of these settings, we need a notion of solution suited to the underlying space's geometry. The difficulty in formulating \eqref{eq:radial-HJ} is that a general metric space need not have a smooth structure on which to define the usual spatial derivative or the class of $C^1$ test functions. We may therefore seek a suitable class of test functions on $\X$ or define solutions without using test functions. In either case, we need to interpret $|\nabla u|$ in an appropriate sense.

To illustrate the different approaches to this problem, we first consider the stationary eikonal equation
\begin{equation}\label{eq:stationary-eikonal}
  |\nabla u|=g \qquad \text{in } \Omega,
\end{equation}
where $\Omega$ is an open subset of $\X$ and $g\in C(\Omega)$. The optimal control interpretation of \eqref{eq:stationary-eikonal} suggests considering $u$ along curves in $\Omega$ and applying the usual one-dimensional viscosity tests to the resulting functions. Giga, Hamamuki and Nakayasu \cite{GHN} developed this curve-based formulation and showed that the value function of the associated optimal control problem solves the eikonal Dirichlet problem. Here, the value function at each point is obtained by taking the infimum of the total cost over all admissible curves joining that point to the boundary. This approach also applies to the Sierpi\'nski gasket, where the solution can be approximated by solving the eikonal equation on finite graphs \cite{CCM}. 

A different approach to Hamilton--Jacobi equations on metric spaces, developed independently by Ambrosio and Feng \cite{AF} and by Gangbo and \'Swi\k{e}ch \cite{GaS2,GaS}, is based on the local slopes of suitable test functions. In particular, Gangbo and \'Swi\k{e}ch \cite{GaS} employed this approach to establish a comparison principle for the Dirichlet problem associated with \eqref{eq:stationary-eikonal} under suitable assumptions.

To explain how the test functions are chosen, let us recall that the local slope and subslope of a function $\psi\colon\Omega\to\R$ at $x\in\Omega$ are given, respectively, by
\[
  |\nabla\psi|(x):=\limsup_{\substack{y\to x\\y\ne x}}\frac{|\psi(y)-\psi(x)|}{d(x,y)},\qquad
  |\nabla^-\psi|(x):=\limsup_{\substack{y\to x\\y\ne x}}\frac{\max\{\psi(x)-\psi(y),0\}}{d(x,y)}.
\]
The key idea of this approach is to employ the squared distance to a fixed point as the base of the test function classes. Indeed, to replace the usual $C^1$ test class, one makes use of the fact that on a geodesic space, the local slope and the subslope of this function agree and are continuous. More precisely, for $x_0\in\X$ and $\kappa\geq0$, the function $\psi(x)=\kappa d^2(x,x_0)$ satisfies
\[
  |\nabla\psi|(x)=|\nabla^-\psi|(x)=2\kappa d(x,x_0),\qquad x\in\X.
\]
Since the two formulations interpret the same eikonal equation differently, it is natural to seek a common characterization of their solutions.

In their study of this question, Liu, Shanmugalingam and Zhou \cite{LShZ} introduced a notion of Monge solution in metric spaces using the subslope of $u$ itself. More precisely, a locally Lipschitz function $u\colon\Omega\to\R$ is a Monge solution of \eqref{eq:stationary-eikonal} if
\[
  |\nabla^-u|(x)=g(x) \qquad\text{for every }x\in\Omega.
\]
In complete length spaces, including the complete geodesic spaces considered here, they proved that if $g$ is positive and locally uniformly continuous in $\Omega$, then the local curve-based solutions, the locally uniformly continuous slope-based solutions and the Monge solutions of \eqref{eq:stationary-eikonal} coincide without prescribing boundary data. In particular, one can characterize viscosity solutions of \eqref{eq:stationary-eikonal} without using test functions. The Monge formulation recalled above originates in the work of Newcomb and Su \cite{NeSu} on discontinuous eikonal equations and has also been developed for more general discontinuous Hamiltonians in Euclidean space \cite{BrDa} and in Carnot groups \cite{EGV}. For further developments in metric spaces, we refer the reader to \cite{LShZ2} for discontinuous eikonal equations and to \cite{LWst} for stability and Perron's method.

Let us now return to the time-dependent equation \eqref{eq:radial-HJ}. The three notions of solution discussed above have also been studied for equations of this form. To see how these notions are related, let us first consider the Cauchy problem. In joint work with Liu \cite{LW}, we showed that for a class of time-independent Hamiltonians and bounded Lipschitz initial data, the value function of the associated optimal control problem is the unique solution in each of the three senses.

To see why these approaches yield the same solution, let us briefly recall how each of them extends to the time-dependent setting. In the curve-based formulation, the connection to the value function follows from the dynamic programming principle \cite{BaCD,So}. Indeed, if the value function $u$ is known at time $t-h$, we can determine $u(x,t)$ by considering the optimal control problem over the shorter interval $[t-h,t]$. To write the corresponding inequalities, let $L$ denote the Legendre transform of $H$ in its second variable, that is,
\begin{equation}\label{eq:Legendre-transform}
  L(x,q):=\sup_{p\geq0}\{pq-H(x,p)\},\qquad x\in\X,\quad q\geq0.
\end{equation}
For $z=(x,t)\in\X\times(0,T)$ and $0<h<t$, we have
\begin{equation}\label{eq:suboptimality}
  u(x,t)\leq u(\gamma(h),t-h)+A_z(\gamma;h)
\end{equation}
along every admissible curve $\gamma$ starting at $x$, where
\begin{equation}\label{eq:integral-cost}
  A_z(\gamma;h):=\int_0^h\left\{L(\gamma(s),|\gamma'|(s))+f(\gamma(s),t-s)\right\}\,ds,\qquad 0\leq h<t,
\end{equation}
and $|\gamma'|$ denotes the metric speed of $\gamma$. Here we have written the cost in a form that also allows $f$ to depend on time, as in \eqref{eq:radial-HJ}.

The infimum of the right-hand side of \eqref{eq:suboptimality} over all admissible curves then equals $u(x,t)$. Moreover, for each $\varepsilon>0$, we may choose a nearly optimal curve $\gamma_\varepsilon$ starting at $x$ such that
\begin{equation}\label{eq:superoptimality}
  u(x,t)\geq u(\gamma_\varepsilon(h),t-h)+A_z(\gamma_\varepsilon;h)-\varepsilon
\end{equation}
for all $0<h<t$. It is important here that a single curve can be chosen for all $h$, although the curve may depend on $\varepsilon$. For Hamiltonians independent of time, Nakayasu \cite{Na1} extended the approach of \cite{GHN} and characterized curve-based subsolutions and supersolutions by the suboptimality inequality \eqref{eq:suboptimality} and the superoptimality inequality \eqref{eq:superoptimality}, respectively.

The same value function also admits a characterization by means of test functions. In their slope-based formulation, Gangbo and \'Swi\k{e}ch \cite{GaS} consider the local slopes of test functions in the spatial variable as in the stationary case and require, in addition, that their time derivatives be continuous. For a class of convex Hamiltonians, they showed that the value function is a slope-based solution of the Cauchy problem and established uniqueness by the comparison principle. We refer to \cite{LiNa} for an application of this approach to the preservation of geodesic convexity.

We finally turn to the Monge formulation developed in \cite{LW}, which provides a characterization of the value function without using test functions. The idea is motivated by the Monge approach to the stationary eikonal equation studied in \cite{LShZ}. To explain this, let us first consider the time-dependent eikonal equation
\begin{equation}\label{eq:time-eikonal}
  \partial_t u+|\nabla u|=f(x,t)\qquad\text{in }\X\times(0,T).
\end{equation}

Suppose that $u$ is locally Lipschitz and that there exists $k\geq0$ such that $f+k\geq0$ and
\begin{equation}\label{eq:k-substitute}
  v(x,t)=u(x,t)+kt
\end{equation}
is nondecreasing in time for each $x\in\X$. We may then formally write $|\partial_t v|+|\nabla v|=f+k$ and regard \eqref{eq:time-eikonal} as a stationary eikonal equation on $\X\times(0,T)$. In analogy with the Monge formulation of \eqref{eq:stationary-eikonal}, we call $u$ a Monge solution of \eqref{eq:time-eikonal} if
\[
  |D^-v|(x,t)=f(x,t)+k\qquad\text{for every }(x,t)\in\X\times(0,T),
\]
where $|D^-v|$ denotes the subslope of $v$ on the product space $\X\times(0,T)$ equipped with the metric
\begin{equation}\label{d-bar}
  \bar d((x,t),(y,s)):=\max\{d(x,y),|t-s|\}.
\end{equation}
For more general equations of the form \eqref{eq:radial-HJ}, the Monge condition takes a similar form, with the subslope of $v$ replaced by a quantity depending on $H$ through its Legendre transform $L$, see Subsection~\ref{subsec:Monge-solutions}.

Using this formulation, we showed in \cite{LW} that the Cauchy problem admits a unique bounded Lipschitz Monge solution under suitable assumptions. This result holds both for the eikonal equation \eqref{eq:time-eikonal} and for a class of Hamilton--Jacobi equations with convex superlinear Hamiltonians. It is worth noting that the equivalence of the three notions of solution for the Cauchy problem established in \cite{LW} relies on comparison with the value function corresponding to the prescribed initial data.

In view of the result of \cite{LShZ} for the stationary eikonal equation, it is of interest to obtain a local counterpart of this equivalence. Such a result would be an important step towards a unified theory of Hamilton-Jacobi equations on metric spaces. In particular, it would enable us to recover the optimality inequalities along curves directly from the viscosity inequalities. Since the slope-based and Monge formulations are already local, we impose \eqref{eq:suboptimality} and \eqref{eq:superoptimality} on a short time interval, as specified in Subsection~\ref{subsec:curve-based-solutions}. The main question of this paper is whether the three formulations characterize the same solutions of \eqref{eq:radial-HJ} in $\X\times(0,T)$ without prescribing initial data.


\subsection{Main result}

We consider the following two cases for the function $H$ in \eqref{eq:radial-HJ}.
\begin{itemize}
\item[\textup{(E)}] $H(x,p)=a(x)p$ for every $x\in\X$ and $p\geq0$, where $a\colon\X\to[0,\infty)$ is uniformly continuous on every bounded subset of $\X$.

\item[\textup{(S)}] $H\colon\X\times[0,\infty)\to\R$ satisfies the following conditions.
\begin{enumerate}
\item[(i)] For each $x\in\X$, $H(x,0)=0$ and $H(x,\cdot)$ is convex and nondecreasing on $[0,\infty)$.
\item[(ii)] $H$ is uniformly continuous on every bounded subset of $\X\times[0,\infty)$.
\item[(iii)] As $p\to\infty$, $H(x,p)/p\to+\infty$ uniformly for $x$ in bounded subsets of $\X$.
\end{enumerate}
\end{itemize}

To specify the class of functions in which we compare solutions, we equip $\X\times(0,T)$ with the metric $\bar d$ given in \eqref{d-bar}. We say that a function on $\X\times(0,T)$ is locally uniformly continuous if it is uniformly continuous on every cylinder $B_r(x)\times[\alpha,\beta]$, where $B_r(x)$ is the open ball of radius $r>0$ centered at $x$ and $0<\alpha<\beta<T$. For functions on $\X$, local uniform continuity means uniform continuity on every bounded subset of $\X$. Following \cite{LW}, we denote by $S(\X\times(0,T))$ the class of functions $u$ that are locally Lipschitz with respect to $\bar d$ and satisfy, for some $k\geq0$,
\begin{equation}\label{eq:one-sided-time-bound}
  u(x,t)-u(x,s)\geq-k(t-s)\qquad\text{for every }x\in\X,\quad 0<s<t<T.
\end{equation}
For bounded functions in this class, we obtain the following local equivalence result. We refer the reader to Section~\ref{sec:preliminaries} for the precise definitions of the three notions of solution.

\begin{thm}[Local equivalence]\label{thm:intro-main-equivalence}
Let $(\X,d)$ be a complete geodesic space and let $T>0$. Suppose that $H$ satisfies either \emph{(E)} or \emph{(S)} and that $f\in C(\X\times(0,T))$ is bounded below and locally uniformly continuous. For every bounded $u\in S(\X\times(0,T))$, the following statements are equivalent.
\begin{enumerate}
\item[(i)] $u$ is a local curve-based solution of \eqref{eq:radial-HJ}.
\item[(ii)] $u$ is a Monge solution of \eqref{eq:radial-HJ}.
\item[(iii)] $u$ is a slope-based solution of \eqref{eq:radial-HJ}.
\end{enumerate}
The same equivalence also holds for subsolutions and for supersolutions.
\end{thm}

Theorem~\ref{thm:intro-main-equivalence} answers the question of local equivalence raised in \cite{LW}. For subsolutions and supersolutions separately, we prove the implications
\[
  \mathrm{(i)}\ \Longrightarrow\ \mathrm{(ii)}\ \Longrightarrow\ \mathrm{(iii)}\ \Longrightarrow\ \mathrm{(i)}.
\]
For subsolutions, these implications follow from Propositions~\ref{prop:sub-curve-Monge}, \ref{prop:sub-Monge-slope} and \ref{prop:sub-slope-curve}, respectively. The corresponding results for supersolutions are given in Propositions~\ref{prop:super-curve-Monge}, \ref{prop:super-Monge-slope} and \ref{prop:super-slope-curve}. Combining the two equivalence results yields the assertion for solutions.

To prove the last implication, we need to recover the suboptimality and superoptimality inequalities along curves from the slope-based viscosity inequalities. For this purpose, we make use of one of the important results of this paper, namely, a local comparison principle for slope-based solutions; see Lemma~\ref{lem:local-comparison}. More precisely, we adapt the domain of dependence argument of Gangbo and \'Swi\k{e}ch \cite[Theorem~3.5]{GaS} to the case where the viscosity inequalities are imposed only in the domain of comparison. Moreover, by assuming a spatial Lipschitz bound on the supersolution, we can treat both the eikonal and superlinear cases. As a consequence, we obtain the short-time estimates for slope-based subsolutions and
supersolutions in Proposition~\ref{prop:frozen-estimates}.

It is worth noting that the boundedness assumption on $u$ in Theorem~\ref{thm:intro-main-equivalence} can be relaxed. In the eikonal case (E), where the speed $a$ may vanish or be unbounded on $\X$, the equivalence holds for every $u\in S(\X\times(0,T))$. In the superlinear case (S), it suffices to assume that $u$ is bounded below; see Remark~\ref{rmk:main-boundedness}.

As a consequence of the local equivalence, we obtain a dynamic programming principle for bounded Monge solutions. More precisely, for each $(x,t)\in\X\times(0,T)$, we can express $u(x,t)$ in terms of the values of $u$ at time $t-\tau$ for all sufficiently small $\tau>0$, see Corollary~\ref{cor:Monge-local-optimality}. Such a representation may fail for larger $\tau$ even for an eikonal equation, as shown in Example~\ref{ex:full-time-superoptimality}. In
Corollary~\ref{cor:Monge-global-optimality} we give sufficient conditions for the formula to hold for every $0<\tau<t$.

We expect that the dynamic programming principle obtained here will also be useful in studying the stability of Monge solutions to time-dependent Hamilton-Jacobi equations. In fact, a similar characterization of Monge solutions in terms of a nonlocal slope plays a crucial role in establishing the stability results for stationary eikonal equations in \cite{LWst}.

The paper is organized as follows. In Section~\ref{sec:preliminaries}, we recall the three notions of solution and establish the local comparison principle and the short-time estimates. Sections~\ref{sec:equivalence} and \ref{sec:optimality} are devoted to the equivalence of subsolutions and supersolutions, respectively. We complete the proof of Theorem~\ref{thm:intro-main-equivalence} in Subsection~\ref{subsec:main-proof}, where we also obtain a short-time estimate for Monge solutions; see Corollary~\ref{cor:uniform-action}. Finally, we discuss the dynamic programming principle in Subsection~\ref{subsec:dynamic-programming}.

\subsection*{Acknowledgments}
The author thanks Professor Qing Liu for helpful discussions and suggestions on this work. ChatGPT was used for language editing, finding examples, and organization of the exposition. The author takes full responsibility for all mathematical statements, arguments, citations, and conclusions in this paper.


\section{Preliminaries}\label{sec:preliminaries}

Throughout this section, let $(\X,d)$ be a complete geodesic space and $T>0$. We write $\X_T:=\X\times(0,T)$ and assume that $f\in C(\X_T)$. We denote by $\overline B_r(x)$ the closed ball of radius $r>0$ centered at $x$. We also denote by $\lip(\X_T)$ and $\lipl(\X_T)$ the classes of Lipschitz continuous and locally Lipschitz continuous functions on $\X_T$, respectively, with respect to the metric $\bar d$ given in \eqref{d-bar}.

Recall that in a geodesic space $\X$, any two points $x,y\in\X$ can be joined by a geodesic, that is, a constant-speed rectifiable curve $\gamma$ whose length $\ell(\gamma)$ equals $d(x,y)$. For a Lipschitz curve $\gamma:[0,h]\to\X$ with $h>0$, the metric speed
\[
  |\gamma'|(s):=\lim_{r\to s}\frac{d(\gamma(r),\gamma(s))}{|r-s|}
\]
exists for almost every $s\in(0,h)$. In particular, if $\gamma$ is a constant-speed geodesic joining $x$ to $y$ in time $h$, then $|\gamma'|(s)=d(x,y)/h$ for every $s\in(0,h)$.

We next recall a few properties of the function $L$ defined in \eqref{eq:Legendre-transform}. Since the source term $f$ is independent of $p$, the Lagrangian associated with the Hamiltonian $H(x,p)-f(x,t)$ is given by $L(x,q)+f(x,t)$. In both cases (E) and (S), since $H(x,0)=0$ and $H(x,\cdot)$ is nondecreasing, we have $L(x,q)\geq 0$ and $L(x,0)=0$ for all $x\in\X$ and $q\geq0$. Moreover, for each $x\in\X$, the function $L(x,\cdot)$ is convex, nondecreasing and lower semicontinuous on $[0,\infty)$, and we recover $H$ by taking the Legendre transform of $L$ in its second variable, see \cite[Proposition~2.1]{Na1}. Thus,
\begin{equation}\label{eq:Fenchel-duality}
  H(x,p)=\sup_{q\geq0}\{pq-L(x,q)\},\qquad x\in\X,\quad p\geq0.
\end{equation}
In the eikonal case (E), substituting $H(x,p)=a(x)p$ into \eqref{eq:Legendre-transform} yields
\begin{equation}\label{eq:eikonal-L}
  L(x,q)=
  \begin{cases}
    0,       & 0\leq q\leq a(x),\\
    +\infty, & q>a(x).
  \end{cases}
\end{equation}
Therefore, the integral cost in \eqref{eq:integral-cost} is finite if and only if $|\gamma'|(s)\leq a(\gamma(s))$ for almost every $s\in(0,h)$.

\begin{rmk}\label{rmk:L-regularity}
We note that under (S), $L$ is bounded and uniformly continuous on $B\times[0,c]$ for every bounded set $B\subset\X$ and every $c>0$. Indeed, by (S)(iii), we may choose $p_c>0$ such that $H(x,p)\geq(c+1)p$ for all $x\in B$ and $p>p_c$. For $0\leq q\leq c$, it follows that $pq-H(x,p)<0$ when $p>p_c$, whereas the value at $p=0$ is zero. Hence,
\[
  L(x,q)=\max_{0\leq p\leq p_c}\{pq-H(x,p)\},\qquad x\in B,\quad 0\leq q\leq c.
\]
In particular, $0\leq L(x,q)\leq cp_c$. To see the uniform continuity, let $\omega$ be a modulus of continuity of $H$ on $B\times[0,p_c]$, as in (S)(ii). Comparing the maxima defining $L(x,q)$ and $L(y,q')$ over the same interval, we obtain
\[
  |L(x,q)-L(y,q')|\leq p_c|q-q'|+\omega(d(x,y)),\qquad x,y\in B,\quad q,q'\in[0,c].
\]
\end{rmk}


\subsection{Local curve-based solutions}
\label{subsec:curve-based-solutions}

We first study the curve-based notions developed in \cite{Na1} for time-dependent Hamilton-Jacobi equations. To formulate the local notion of a curve-based solution of \eqref{eq:radial-HJ} in terms of the suboptimality and superoptimality inequalities, we introduce the two classes of curves used below. For $x\in\X$, $\tau>0$, and $c>0$, we set
\begin{equation}\label{eq:curve-class}
  \Gamma_x^c(\tau):=\left\{\gamma\in\operatorname{Lip}([0,\tau];\X): \gamma(0)=x,\; |\gamma'|(s)\leq c\text{ for a.e. }s\in(0,\tau)\right\}.
\end{equation}
Within this class, we consider the admissible curves obtained by adapting Nakayasu's definition to the interval $[0,\tau]$, see \cite[Definition~2.4]{Na1}.

\begin{defi}[Admissible curves]\label{def:admissible-curves}
For $x\in\X$, $\tau>0$, and $c>0$, a curve $\gamma\in\Gamma_x^c(\tau)$ is called \emph{admissible} if there exists a partition $0=s_0<s_1<\cdots<s_N=\tau$ such that, for each $i=1,\ldots,N$, the metric speed $|\gamma'|$ is equal to a constant $q_i\in[0,c]$ almost everywhere on $(s_{i-1},s_i)$ and the function $s\mapsto L(\gamma(s),q_i)$ is finite and continuous on $[s_{i-1},s_i]$. We denote the class of such curves by $\mathcal A_x^c(\tau)$.
\end{defi}

In \cite{LW}, it was observed that the value function for the Cauchy problem associated with \eqref{eq:time-eikonal} can be expressed using either class of curves with speed bounded by one. Here we consider the corresponding question for the local suboptimality and superoptimality inequalities. For $z=(x,t)\in\X_T$, $0<h<t$ and $\gamma\in\lip([0,h];\X)$ starting at $x$, we write $A_z(\gamma;h)$ for the integral cost in \eqref{eq:integral-cost}, with $A_z(\gamma;0)=0$.

\begin{prop}\label{prop:curve-class-equivalence}
Let $(\X,d)$ be a complete geodesic space and let $T>0$. Suppose that $H$ satisfies either \emph{(E)} or \emph{(S)} and that $f\in C(\X_T)$ is bounded below and locally uniformly continuous. Let $u\in S(\X_T)$ be bounded. Each of the following conditions holds with $\mathcal B=\mathcal A$ if and only if it holds with $\mathcal B=\Gamma$.
\begin{enumerate}
\item[\textup{(i)}] For every $z=(x,t)\in\X_T$ and every $c>0$, there exists $\tau_0\in(0,t)$ such that \eqref{eq:suboptimality} holds for all $0<h\leq\tau_0$ and all $\gamma\in\mathcal B_x^c(h)$.

\item[\textup{(ii)}] For every $z=(x,t)\in\X_T$, there exist $c\geq1$ and $\tau_0\in(0,t)$ such that, for every $\varepsilon>0$, there exists a curve $\gamma_\varepsilon\in\mathcal B_x^c(\tau_0)$ satisfying \eqref{eq:superoptimality} for all $h\in[0,\tau_0]$.
\end{enumerate}
\end{prop}

We give the proof of Proposition~\ref{prop:curve-class-equivalence} in Subsection~\ref{subsec:main-proof}. In view of Proposition~\ref{prop:curve-class-equivalence}, we use the Lipschitz class in the following definition of local curve-based solutions.

\begin{defi}\label{def:curve-based-solutions}
Let $u\in C(\X_T)$. We say that $u$ is a \emph{local curve-based subsolution} of \eqref{eq:radial-HJ} if, for every $z=(x,t)\in\X_T$ and every $c>0$, there exists $\tau_0\in(0,t)$ such that
\[
  u(x,t)\leq u(\gamma(h),t-h)+A_z(\gamma;h)
\]
for every $0<h\leq\tau_0$ and every $\gamma\in\Gamma_x^c(h)$.

We say that $u$ is a \emph{local curve-based supersolution} of \eqref{eq:radial-HJ} if, for every $z=(x,t)\in\X_T$, there exist $c\geq1$ and $\tau_0\in(0,t)$ such that, for every $\varepsilon>0$, there is a curve $\gamma_\varepsilon\in\Gamma_x^c(\tau_0)$ satisfying
\[
  u(x,t)\geq u(\gamma_\varepsilon(h),t-h)+A_z(\gamma_\varepsilon;h)-\varepsilon
  \qquad\text{for all }h\in[0,\tau_0].
\]
A function $u$ is a \emph{local curve-based solution} of \eqref{eq:radial-HJ} if it is both a local curve-based subsolution and a local curve-based supersolution of \eqref{eq:radial-HJ}.
\end{defi}

\begin{rmk}
For Hamiltonians independent of time, Nakayasu characterized curve-based subsolutions and supersolutions by suboptimality and superoptimality along admissible curves over every interval $[0,h]$ with $h<t$, see \cite[Propositions~3.1 and~3.2]{Na1}. In Definition~\ref{def:curve-based-solutions}, we impose these inequalities on a short time interval, which makes it a local version, and allow the source $f$ in \eqref{eq:integral-cost} to depend on time.
\end{rmk}


\subsection{Monge solutions}\label{subsec:Monge-solutions}

We next recall how Monge solutions are defined in \cite{LW} for the time-dependent equation. As in the eikonal case discussed in the Introduction, the first step is to write the equation in terms of an unknown that is nondecreasing in time. For $k\geq0$, we denote by $S_k(\X_T)$ the class of functions in $S(\X_T)$ for which \eqref{eq:one-sided-time-bound} holds with this choice of $k$. 

Throughout this subsection, we assume in addition that $f$ is bounded below on $\X_T$. Thus, for $u\in S(\X_T)$, we may choose $k\geq0$ so that $u\in S_k(\X_T)$ and $f_k:=f+k\geq0$ on $\X_T$. Then $v$ given by \eqref{eq:k-substitute} is nondecreasing in time for each $x\in\X$, and \eqref{eq:radial-HJ} takes the form
\begin{equation}\label{eq:main_v}
  \partial_t v+H(x,|\nabla v|)=f_k(x,t)\qquad\text{in }\X_T.
\end{equation}
To state the Monge condition for both cases (E) and (S), we use the function $L$ defined in \eqref{eq:Legendre-transform}. For $(x,t)\in\X_T$ and $v\in S(\X_T)$, we set
\begin{equation}\label{eq DL-slope}
  |D_L^-v|(x,t):=\limsup_{y\to x,\,s\to t^-}
  \left\{\frac{v(x,t)-v(y,s)}{t-s}-L\left(x,\frac{d(x,y)}{t-s}\right)\right\}.
\end{equation}
The quantity $|D_L^-v|$ formally represents the left-hand side of \eqref{eq:main_v}. We then use it to define Monge solutions for \eqref{eq:radial-HJ} as follows.

\begin{defi}\label{def monge general}
A function $u\in S(\X_T)$ is a Monge solution (resp., subsolution, supersolution) of \eqref{eq:radial-HJ} if there exists $k\geq0$ such that $u\in S_k(\X_T)$, $f_k\geq0$, and $v$ given in \eqref{eq:k-substitute} satisfies
\begin{equation}\label{subslope-gen1}
 |D_L^-v|(x,t)=f_k(x,t)\qquad(\text{resp.,}\leq ,\; \geq),\qquad \text{for all }(x,t)\in\X_T.
\end{equation}
\end{defi}

The above definition is independent of the admissible choice of $k$. Indeed, if we replace $k$ by $k+m$ with $m\geq0$, then $f_{k+m}=f_k+m$, and it follows from \eqref{eq DL-slope} that
\[
  |D_L^-(v+mt)|(x,t)=|D_L^-v|(x,t)+m.
\]

Note also that when $a\equiv1$ and $v$ is nondecreasing in time, the quantity $|D_L^-v|$ agrees with the space-time subslope $|D^-v|$ introduced in Subsection~\ref{subsec:background}. Indeed, in view of \eqref{d-bar} and the monotonicity of $v$ in time, we have
\begin{align*}
  |D^-v|(x,t)
  &=\limsup_{\substack{(y,s)\to(x,t)\\(y,s)\ne(x,t)}}
    \frac{\max\{v(x,t)-v(y,s),0\}}
         {\max\{d(x,y),|t-s|\}}\\
  &=\limsup_{h\to0^+}\sup_{d(x,y)\leq h}
    \frac{v(x,t)-v(y,t-h)}{h}=|D_L^-v|(x,t).
\end{align*}
For the second equality, note that $v(y,t-h)\leq v(y,s)$ for $h=\bar d((x,t),(y,s))$ sufficiently small. Taking $y=x$ shows that the supremum is nonnegative.

We can also characterize the quantity $|D_L^-v|$ given in \eqref{eq DL-slope} by means of the following Hopf-Lax operator. For $w\in S(\X_T)$, we set
\begin{equation}\label{eq:Monge-operator}
  K_h[w](x,t):=\inf_{y\in\X}\left\{w(y,t-h)+hL\left(x,\frac{d(x,y)}{h}\right)\right\},\qquad (x,t)\in\X_T,\quad 0<h<t.
\end{equation}
In the eikonal case (E), \eqref{eq:eikonal-L} shows that $L(x,d(x,y)/h)$ vanishes for $d(x,y)\leq a(x)h$ and is infinite otherwise. Thus, \eqref{eq:Monge-operator} reduces to
\begin{equation}\label{eq:eikonal-K}
 K_h[w](x,t)=\inf_{d(x,y)\leq a(x)h}w(y,t-h),\qquad (x,t)\in\X_T,\quad 0<h<t.
\end{equation}
In particular, if $a(x)=0$, then $K_h[w](x,t)=w(x,t-h)$. By \eqref{eq:eikonal-L}, the restriction $d(x,y)\leq a(x)(t-s)$ also applies in \eqref{eq DL-slope}. Writing $h=t-s$ and using \eqref{eq:eikonal-K} for $v$, we obtain
\begin{align*}
  |D_L^-v|(x,t)&=\limsup_{h\to0^+}\sup_{d(x,y)\leq a(x)h}\frac{v(x,t)-v(y,t-h)}{h}\\
  &=\limsup_{h\to0^+}\frac{v(x,t)-K_h[v](x,t)}{h},\qquad (x,t)\in\X_T.
\end{align*}
The following lemma extends the characterization of $|D_L^-v|$ in terms of $K_h$ to case (S) when $v$ is bounded below.

\begin{lem}\label{lem:local}
Let $(\X,d)$ be a complete geodesic space and $T>0$. Assume that $H$ satisfies either \emph{(E)} or \emph{(S)}. Let $v\in S_0(\X_T)$. In case \emph{(S)}, assume in addition that $v$ is bounded below on $\X_T$. For every $(x_0,t_0)\in\X_T$, there exist $r>0$, $R\geq1$ and $0<h_0<t_0-r$ such that
\[
  Q:=B_r(x_0)\times(t_0-r,t_0+r)\subset\X_T
\]
and, for every $(x,t)\in Q$ and $0<h<h_0$, we have
\begin{equation}\label{eq:local}
  \frac{v(x,t)-K_h[v](x,t)}{h}=\sup_{d(x,y)\leq Rh}
  \left\{\frac{v(x,t)-v(y,t-h)}{h}-L\left(x,\frac{d(x,y)}{h}\right)\right\}.
\end{equation}
Consequently,
\begin{equation}\label{eq:DL-Monge-operator}
  |D_L^-v|(x,t)=\limsup_{h\to0^+}\frac{v(x,t)-K_h[v](x,t)}{h},\qquad (x,t)\in\X_T.
\end{equation}
\end{lem}

\begin{proof}
Fix $(x_0,t_0)\in\X_T$ and choose $r>0$ small enough that $v$ is $\lambda$-Lipschitz on
\[
  B_{3r}(x_0)\times(t_0-3r,t_0+3r)\subset\X_T
\]
for some $\lambda>0$. In case (E), by the continuity of $a$, we may choose a smaller $r$ so that $a(x)\leq R:=a(x_0)+1$ on $B_r(x_0)$, and both assertions then follow from \eqref{eq:eikonal-L} and \eqref{eq:eikonal-K} as above.

We now assume (S) holds. For $(x,t)\in Q$, $0<h<r$, and $y\in\X$, let
\[
  G_h(x,t;y):=\frac{v(x,t)-v(y,t-h)}{h}-L(x,q),\qquad q:=\frac{d(x,y)}{h}.
\]
Since $v(x,\cdot)$ is nondecreasing and $L(x,0)=0$, we have $G_h(x,t;x)\geq0$. It therefore suffices for \eqref{eq:local} to show that $G_h(x,t;y)<0$ whenever $d(x,y)>Rh$, uniformly for $(x,t)\in Q$ and all sufficiently small $h$.

Let $B=B_{3r}(x_0)$. For each $p\geq0$, by (S)(ii) and the fact that $H(x,0)=0$, we have $M_p:=\sup_{x\in B}H(x,p)<\infty$. For every $C\geq0$, taking $p=C+1$ in the Legendre transform
\eqref{eq:Legendre-transform} yields
\[
  Cq-L(x,q)\leq M_{C+1}-q,\qquad \text{for all }x\in B,\ q\geq0.
\]
Hence, as in \cite[Remark~2.2]{Na1}, we obtain
\begin{equation}\label{eq:coercivity}
  \sup_{\substack{x\in B,\,q\geq R}}\{Cq-L(x,q)\}\ \to\ -\infty
  \qquad\text{as }R\to\infty.
\end{equation}

We first consider $y\in\X$ with $d(x,y)\geq r$. Since $v$ is bounded below on $\X_T$ and Lipschitz on $Q$, the quantity
\[
  m:=\sup_Q v-\inf_{\X_T}v
\]
is finite. For such $y$, we have $q\geq r/h$ and hence $m/h\leq (m/r)q$. Applying \eqref{eq:coercivity} with $C=m/r$, we obtain
\begin{equation}\label{eq:localization-far}
  \sup_{d(x,y)\geq r}G_h(x,t;y)\leq\sup_{\substack{\xi\in B,\,q\geq r/h}}
  \left\{\frac{m}{r}q-L(\xi,q)\right\}\ \to\ -\infty\qquad\text{as }h\to0^+,
\end{equation}
uniformly for $(x,t)\in Q$. 

On the other hand, if $d(x,y)<r$, then $(x,t)$ and $(y,t-h)$ both belong to the larger cylinder on which $v$ is $\lambda$-Lipschitz. Thus,
\begin{equation}\label{eq:localization-near}
  G_h(x,t;y)\leq\lambda\max\{1,q\}-L(x,q).
\end{equation}
By \eqref{eq:coercivity} with $C=\lambda$, we may choose $R\geq1$ so that the right-hand side of \eqref{eq:localization-near} is negative whenever $q>R$. This excludes the points with $Rh<d(x,y)<r$. In view of \eqref{eq:localization-far}, we may also choose $0<h_0<\min\{r/R,t_0-r\}$ so that $G_h(x,t;y)<0$ whenever $d(x,y)\geq r$ and $0<h<h_0$. Recalling that $G_h(x,t;x)\geq0$, we conclude that
\begin{equation}\label{eq:localization-suprema}
  \frac{v(x,t)-K_h[v](x,t)}{h}=\sup_{y\in\X}G_h(x,t;y)=\sup_{d(x,y)\leq Rh}G_h(x,t;y)
\end{equation}
for every $(x,t)\in Q$ and $0<h<h_0$. This proves \eqref{eq:local}.

Finally, fix $(x,t)\in Q$. Since $d(x,y)\leq Rh$ implies $y\to x$ as $h\to0^+$, it follows from \eqref{eq DL-slope} that
\[
  \limsup_{h\to0^+}\sup_{d(x,y)\leq Rh}G_h(x,t;y)\leq |D_L^-v|(x,t)
  \leq \limsup_{h\to0^+}\sup_{y\in\X}G_h(x,t;y).
\]
By \eqref{eq:localization-suprema}, the two outer terms coincide and are equal to the right-hand side of \eqref{eq:DL-Monge-operator}. This proves the desired formula.
\end{proof}

The following example shows that the assumption that $v$ is bounded below in Lemma~\ref{lem:local} cannot, in general, be omitted in case (S).

\begin{example}
Let $\X=\R$ and $H(p)=p^2/2$, so that $L(q)=q^2/2$. Consider $u(x,t)=-x^4$, which is a smooth solution of
\[
  u_t+\frac{1}{2}|u_x|^2=8x^6\qquad\text{in }\R\times(0,T).
\]
Clearly, $u\in S_0(\X_T)$ and $u$ is unbounded below. For every $0<h<t<T$, we have
\[
  K_h[u](0,t)=\inf_{y\in\R}\left\{-y^4+\frac{y^2}{2h}\right\}=-\infty,
\]
since the expression inside the infimum tends to $-\infty$ as $|y|\to\infty$. On the other hand, for $0<h<\min\{t,1/2\}$, we have $-y^4+\frac{y^2}{2h}=y^2(\frac{1}{2h}-y^2)\geq0$ for all $|y|\leq1$, with equality at $y=0$. Hence, for any $R\geq1$ and all sufficiently small $h>0$,
\[
  \inf_{|y|\leq Rh}\left\{-y^4+\frac{y^2}{2h}\right\}=0,
\]
which shows that \eqref{eq:local} fails. Moreover, it follows from the same estimate and \eqref{eq DL-slope} that
\[
  |D_L^-u|(0,t)=0,\qquad\limsup_{h\to0^+}\frac{u(0,t)-K_h[u](0,t)}{h}=+\infty.
\]
Thus, \eqref{eq:DL-Monge-operator} also fails.
\end{example}

We next use \eqref{eq:DL-Monge-operator} to illustrate why we consider a local version of superoptimality in Definition~\ref{def:curve-based-solutions}. Recall that in \cite[Proposition~3.2]{Na1}, for each $\varepsilon>0$, the superoptimality inequality is required to hold along a single admissible curve for all $0<h<t$. The following example shows that, under (E), even a bounded Monge solution may fail to satisfy this property.

\begin{example}\label{ex:full-time-superoptimality}
Let $\X=[1,\infty)$ be equipped with the usual distance and consider
\[
  u_t+x^2|\nabla u|=1\qquad\text{in }\X\times(0,4).
\]
Since $a(x)=x^2$ is uniformly continuous on bounded subsets of $\X$, assumption (E) is satisfied. Note, however, that $a$ is unbounded on $\X$ and hence the Hamiltonian does not satisfy assumption (A3) in \cite{Na1}.

Consider the function $u(x,t)=1/x$. Since $u$ is decreasing in $x$, the infimum in \eqref{eq:eikonal-K} is attained at $y=x+hx^2$. Thus, for every $(x,t)\in\X_T$, we have
\[
  \frac{u(x,t)-K_h[u](x,t)}{h}=\frac{1}{h}\left(\frac{1}{x}-\frac{1}{x+hx^2}\right)=\frac{1}{1+hx}\ \to\ 1\qquad\text{as }h\to0^+.
\]
Since $u\in S_0(\X_T)$, it follows from \eqref{eq:DL-Monge-operator} that $u$ is a bounded Monge solution.

Let us now examine the superoptimality inequality at $z=(1,3)$. We first show that for a short time, the superoptimality condition \eqref{eq:superoptimality} holds. Taking
\[
  \gamma(s)=\frac{1}{1-s},\qquad 0\leq s\leq\frac12,
\]
we have $|\gamma'|(s)=a(\gamma(s))\leq4$. Hence, $\gamma\in\Gamma_1^4(1/2)$ and, by \eqref{eq:eikonal-L},
\[
  u(\gamma(h),3-h)+A_z(\gamma;h)=1-h+h=u(1,3)\qquad\text{for all }0\leq h\leq\frac12.
\]

However, since $u>0$, $L\geq0$ and $f\equiv1$, for every Lipschitz curve $\gamma:[0,2]\to\X$ with $\gamma(0)=1$, we have
\[
  u(\gamma(2),1)+A_z(\gamma;2)\geq2>u(1,3)+\frac12.
\]
Thus, \eqref{eq:superoptimality} fails for $h=2$ and $\varepsilon=1/2$, regardless of the choice of $\gamma$.
\end{example}


\subsection{Slope-based solutions}\label{subsec:slope-based-solutions}

We now recall the slope-based formulation of Gangbo and \'Swi\k{e}ch \cite{GaS}. As in the stationary case discussed in Subsection~\ref{subsec:background}, we use the local slope and the subslope (superslope) of a test function, taking the slopes in the spatial variable with time fixed. More precisely, for $w\colon\X_T\to\R$ we write
\[
  |\nabla w|(x,t):=|\nabla(w(\cdot,t))|(x),\qquad|\nabla^\pm w|(x,t):=
  \limsup_{\substack{y\to x\\y\ne x}}
  \frac{\bigl(\pm(w(y,t)-w(x,t))\bigr)_+}{d(x,y)},
\]
where $r_+:=\max\{r,0\}$. In particular, the superslope $|\nabla^+w|$ coincides with the subslope of $-w$. If $\X$ consists of a single point, we set all three slopes equal to zero.

Following \cite{GaS,LiNa}, we consider test functions of the form $\psi=\psi_1+\psi_2$, where only the first component is required to have a continuous local slope.

\begin{defi}\label{def test functions}
We say that $\psi=\psi_1+\psi_2$ is a \emph{subsolution test function} on $\X_T$ if $\psi_1,\psi_2\in\lipl(\X_T)$ have continuous time derivatives and
\[
  |\nabla^-\psi_1|=|\nabla\psi_1|\in C(\X_T).
\]
We denote the class of such test functions by $\underline\C$. Similarly, $\psi$ is a \emph{supersolution test function} if $-\psi\in\underline\C$, or equivalently if the same conditions hold with $|\nabla^-\psi_1|$ replaced by $|\nabla^+\psi_1|$. We denote this class by $\overline\C$.
\end{defi}

For a locally bounded function $w$ on $\X_T$, let $w^*$ denote its upper semicontinuous envelope with respect to $\bar d$. Following \cite[Section~2]{GaS}, we set $H(x,p)=H(x,0)$ for $p<0$. Since $H(x,\cdot)$ is nondecreasing in both (E) and (S), the minimum and maximum of $H(x,\cdot)-f(x,t)$ on $[p-\eta,p+\eta]$ are attained at $p-\eta$ and $p+\eta$, respectively. Taking $p=|\nabla\psi_1|(x,t)$ and $\eta=|\nabla\psi_2|^*(x,t)$ in the viscosity inequalities of \cite{GaS}, we obtain the following slope-based formulation for \eqref{eq:radial-HJ}.

\begin{defi}\label{def slope-based sols}
A locally bounded upper semicontinuous function $u\colon\X_T\to\R$ is a \emph{slope-based subsolution} of \eqref{eq:radial-HJ} if, whenever $u-\psi$ has a local maximum at $(x,t)\in\X_T$ for $\psi=\psi_1+\psi_2\in\underline\C$, we have
\begin{equation}\label{slope_sub_gen}
  \partial_t\psi(x,t)+H\bigl(x,|\nabla\psi_1|(x,t)-|\nabla\psi_2|^*(x,t)\bigr)\leq f(x,t).
\end{equation}
A locally bounded lower semicontinuous function $u\colon\X_T\to\R$ is a \emph{slope-based supersolution} of \eqref{eq:radial-HJ} if, whenever $u-\psi$ has a local minimum at $(x,t)\in\X_T$ for $\psi=\psi_1+\psi_2\in\overline\C$, we have
\begin{equation}\label{slope_super_gen}
  \partial_t\psi(x,t)+H\bigl(x,|\nabla\psi_1|(x,t)+|\nabla\psi_2|^*(x,t)\bigr)\geq f(x,t).
\end{equation}
We call $u\in C(\X_T)$ a \emph{slope-based solution} of \eqref{eq:radial-HJ} if it is both a slope-based subsolution and a slope-based supersolution of \eqref{eq:radial-HJ}.
\end{defi}

By adding a constant to $\psi$, we may assume that $u=\psi$ at the point of maximum or minimum. We then say that $\psi$ touches $u$ from above or below, respectively. The above definition also applies to any open subset of $\X_T$. Moreover, by taking a suitable nonnegative smooth cutoff function in time, we may consider test functions defined on $\X\times I$ for any open interval $I\subset(0,T)$ containing the time of the touching point.

In Subsection~\ref{subsec:Monge-solutions}, we have seen how the Hopf-Lax operator can be used to characterize Monge solutions. It also plays an important role in deriving the suboptimality and superoptimality inequalities for slope-based subsolutions and supersolutions, respectively. To this end, we first consider the equation obtained by fixing the spatial argument of $H$ at $\xi\in\X$ and taking a constant source $b\in\R$, namely,
\begin{equation}\label{eq:constant-source}
  \partial_t w+F_\xi(|\nabla w|)=b
  \qquad\text{in }\X_T,
\end{equation}
where $F_\xi(p):=H(\xi,p)$. Denoting by $J_\xi(q):=L(\xi,q)$ the Legendre transform of $F_\xi$, we introduce the corresponding Hopf--Lax operator
\[
  K_h^\xi[g](x):=\inf_{y\in\X}
  \left\{g(y)+hJ_\xi\left(\frac{d(x,y)}{h}\right)\right\},\qquad x\in\X,\quad h>0,
\]
for any bounded function $g\colon\X\to\R$, and set $K_0^\xi[g]=g$. For a bounded function $w$ on $\X_T$, we also write
\[
  K_h^\xi[w](x,t):=K_h^\xi[w(\cdot,t-h)](x),
  \qquad (x,t)\in\X_T,\quad 0<h<t.
\]
In particular, taking $\xi=x$, we recover the operator introduced in \eqref{eq:Monge-operator}, that is, $K_h^x[w](x,t)=K_h[w](x,t)$ for every bounded $w\in S(\X_T)$.

An advantage of fixing $\xi\in\X$ is that the corresponding Hopf-Lax operator enjoys the semigroup property, which enables us to establish its Lipschitz continuity in time for Lipschitz initial data. We recall below this property together with several other estimates needed in the sequel. For related results, see \cite[Section~7]{GaS2} and \cite[Section~4]{LiNa}, and for the quadratic case on compact length spaces, see \cite{LoVi}.

\begin{lem}\label{lem:Monge-semigroup}
Let $(\X,d)$ be a complete geodesic space and suppose that $H$ satisfies either \emph{(E)} or \emph{(S)}. Fix $\xi\in\X$ and let $g\colon\X\to\R$ be bounded and $\lambda$-Lipschitz for some $\lambda>0$. Then
\begin{equation}\label{eq:action-semigroup}
  K_h^\xi[K_s^\xi[g]]=K_{h+s}^\xi[g],\qquad h,s\geq0.
\end{equation}
Moreover, for every $x,y\in\X$, we have
\begin{equation}\label{eq:semigroup-regularity}
  \begin{aligned}
    |K_h^\xi[g](x)-K_h^\xi[g](y)|
    &\leq\lambda d(x,y), && h\geq0,\\
    0\leq K_s^\xi[g](x)-K_h^\xi[g](x)
    &\leq(h-s)F_\xi(\lambda), && 0\leq s<h.
  \end{aligned}
\end{equation}
Furthermore, there exists $c\geq1$, depending only on $F_\xi$ and $\lambda$, such that
\begin{equation}\label{eq:action-finite-speed}
  K_h^\xi[g](x)=\inf_{y\in\overline B_{ch}(x)}
  \left\{g(y)+hJ_\xi\left(\frac{d(x,y)}{h}\right)\right\},\qquad x\in\X,\quad h>0.
\end{equation}
\end{lem}

\begin{proof}
Since $J_\xi\geq0$ and $J_\xi(0)=0$, we have $\inf_\X g\leq K_h^\xi[g](x)\leq g(x)$ for all $h\geq0$. For $h,s>0$ and $x,y,z\in\X$, it follows from the triangle inequality and the monotonicity and convexity of $J_\xi$ that
\[
  (h+s)J_\xi\left(\frac{d(x,y)}{h+s}\right)
  \leq hJ_\xi\left(\frac{d(x,z)}{h}\right)
       +sJ_\xi\left(\frac{d(z,y)}{s}\right).
\]
Equality holds if we take $z=\gamma(h)$, where $\gamma$ is a constant-speed geodesic joining $x$ to $y$ on $[0,h+s]$. Adding $g(y)$ and taking the infimum first over $z$ and then over $y$, we obtain \eqref{eq:action-semigroup}. The identity also holds for $h=0$ or $s=0$ by the definition of $K_0^\xi$.

To prove the spatial Lipschitz estimate in
\eqref{eq:semigroup-regularity}, fix $h>0$ and $x,y\in\X$. For each $z\in\X$, we take a point $a$ on a geodesic from $x$ to $z$ such that $d(x,a)=\min\{d(x,z),d(y,z)\}$. Then
\[
  d(x,a)\leq d(y,z),\qquad
  d(a,z)=\bigl(d(x,z)-d(y,z)\bigr)_+\leq d(x,y).
\]
By the monotonicity of $J_\xi$ and the Lipschitz continuity of $g$, we therefore have
\begin{equation}\label{eq:HL_01}
  K_h^\xi[g](x)\leq g(a)+hJ_\xi\left(\frac{d(x,a)}{h}\right)
  \leq g(z)+hJ_\xi\left(\frac{d(y,z)}{h}\right)+\lambda d(x,y).
\end{equation}
Taking the infimum over $z$ in \eqref{eq:HL_01} and interchanging $x$ and $y$ yield the desired estimate.

We next compare $K_h^\xi[g]$ with $g$. Writing $q=d(x,y)/h$, we obtain from \eqref{eq:Legendre-transform} that
\[
  g(y)+hJ_\xi(q)\geq g(x)+h\bigl(J_\xi(q)-\lambda q\bigr)\geq g(x)-hF_\xi(\lambda).
\]
Since we may take $y=x$ in the infimum, it follows that
\begin{equation}\label{eq:action-initial-trace}
  -hF_\xi(\lambda)\leq K_h^\xi[g](x)-g(x)\leq0,
  \qquad x\in\X,\quad h>0.
\end{equation}
For $0<s<h$, the function $K_s^\xi[g]$ is also bounded and $\lambda$-Lipschitz. Applying \eqref{eq:action-initial-trace} to this function at time $h-s$ and using \eqref{eq:action-semigroup}, we obtain the second estimate in \eqref{eq:semigroup-regularity}.

Finally, taking $p=\lambda+1$ in \eqref{eq:Legendre-transform}, we have
\[
  g(y)+hJ_\xi(q)\geq g(x)+h\bigl(q-F_\xi(\lambda+1)\bigr).
\]
The right-hand side exceeds $g(x)$ whenever $q>F_\xi(\lambda+1)$. Thus, \eqref{eq:action-finite-speed} holds with $c=\max\{1,F_\xi(\lambda+1)\}$. In case (E), we may also take $c=\max\{1,a(\xi)\}$ by \eqref{eq:eikonal-L}.
\end{proof}

For the local comparison argument below, we shall need the fact that the Hopf-Lax formula provides a slope-based solution of \eqref{eq:constant-source}. It is worth noting that the semigroup property \eqref{eq:action-semigroup} also enables us to verify the Monge condition directly by means of Lemma~\ref{lem:local}.

\begin{prop}\label{prop:constant-source-solutions}
Let $(\X,d)$ be a complete geodesic space and $T>0$. Assume that $H$ satisfies either \emph{(E)} or \emph{(S)}. Fix $\xi\in\X$ and $b\in\R$, and let $g\in\lip(\X)$ be bounded. Then the function
\[
  w_b(x,t):=K_t^\xi[g](x)+bt,\qquad (x,t)\in\X\times[0,T),
\]
is a bounded Lipschitz solution of \eqref{eq:constant-source} in both the Monge and the slope-based senses, with $w_b(\cdot,0)=g$.
\end{prop}

\begin{proof}
Let $\lambda>0$ be a Lipschitz constant of $g$. The boundedness of $w_b$ follows from
$\inf_\X g\leq K_t^\xi[g](x)\leq g(x)$. Moreover,
\eqref{eq:semigroup-regularity} yields
\[
  |w_b(x,t)-w_b(y,s)|\leq\lambda d(x,y)
  +\bigl(|b|+F_\xi(\lambda)\bigr)|t-s|
\]
for all $x,y\in\X$ and $s,t\in[0,T)$. In particular, $w_b(\cdot,t)$ converges to $g$ uniformly on $\X$ as $t\to0^+$.

To verify the Monge condition, observe that
\[
  w_b(x,t)-w_b(x,s)\geq\bigl(b-F_\xi(\lambda)\bigr)(t-s),
  \qquad x\in\X,\quad 0<s<t<T.
\]
Taking $k=\max\{F_\xi(\lambda)-b,0\}$, we have $w_b\in S_k(\X_T)$ and $b+k\geq0$. For $v_b:=w_b+kt$, the semigroup property \eqref{eq:action-semigroup} implies that
\[
  K_h^\xi[v_b](x,t)=K_h^\xi[K_{t-h}^\xi[g]](x)+(b+k)(t-h)=v_b(x,t)-(b+k)h,\qquad 0<h<t.
\]
Since $v_b\in S_0(\X_T)$ is bounded, we may apply Lemma~\ref{lem:local} with $H$ and $L$ replaced by $F_\xi$ and $J_\xi$, respectively, to obtain
\[
  |D_{J_\xi}^-v_b|(x,t)=\limsup_{h\to0^+}
  \frac{v_b(x,t)-K_h^\xi[v_b](x,t)}{h}=b+k.
\]
This proves that $w_b$ is a Monge solution.

It remains to verify that $w_b$ is a slope-based solution of \eqref{eq:constant-source}. Since $\psi$ touches $w_b$ from above or below if and only if $\psi-bt$ touches $w_0$ in the same sense, it suffices to consider the case $b=0$. Suppose first that (S) holds. Since $F_\xi$ is continuous, convex, nondecreasing and superlinear on $[0,\infty)$ with $F_\xi(0)=0$, the assertion follows directly from
\cite[Theorem~4.2]{LiNa}.

In case (E), we first assume that $a(\xi)>0$. By \eqref{eq:eikonal-L}, we have
\[
  K_t^\xi[g](x)=W(x,a(\xi)t),\qquad
  W(x,s):=\inf_{d(x,y)\leq s}g(y).
\]
It follows from \cite[Theorem~4.6]{LiNa} that $W$ is a slope-based solution of
\[
  \partial_s W+|\nabla W|=0
  \qquad\text{in }\X\times(0,\infty).
\]
By the change of variable $s=a(\xi)t$, we thus obtain that $K_t^\xi[g]$ is a slope-based solution of \eqref{eq:constant-source} with $b=0$.

Finally, if $a(\xi)=0$, then $K_t^\xi[g](x)=g(x)$. The assertion follows immediately, since any test function that touches $g$ from above or below at an interior point has a zero time derivative at that point.
\end{proof}

In order to derive the optimality inequalities, we shall compare a slope-based subsolution or supersolution of \eqref{eq:radial-HJ} with the solution given by the Hopf-Lax formula in Proposition~\ref{prop:constant-source-solutions}. Since the estimates on $H$ and $f$ needed for this comparison are local, we seek a comparison principle that applies when the viscosity inequalities are satisfied only in a neighborhood of a given point. For this purpose, we adapt the argument of Gangbo and \'Swi\k{e}ch \cite[Theorem~3.5]{GaS} for the domain of dependence of viscosity solutions.

Let $x_0\in\X$, $r>1$ and $B=B_{r-1}(x_0)$. Given a spatial Lipschitz bound $\lambda\geq0$ for the supersolution, we choose $c\geq1$ such that
\begin{equation}\label{eq:comparison-H-Lipschitz}
  |H(x,p)-H(x,q)|\leq c|p-q|,
  \qquad x\in B,\quad 0\leq p,q\leq\lambda.
\end{equation}
Indeed, in both cases (E) and (S), it follows from the convexity and monotonicity of $H(x,\cdot)$ that
\[
  0\leq\frac{H(x,p)-H(x,q)}{p-q}
  \leq H(x,\lambda+1)-H(x,\lambda)
\]
for all $x\in B$ and $0\leq q<p\leq\lambda$. In case (E), the right-hand side equals $a(x)$, which is bounded on $B$ by the uniform continuity of $a$ and the geodesic property of $\X$. In case (S), the boundedness of $H(\cdot,\lambda+1)$ on $B$ follows as in the proof of Lemma~\ref{lem:local}.

Following \cite{GaS}, we consider the domain
\[
  Q_r(x_0):=\{(x,t)\in\X\times[0,\theta):
  d(x,x_0)<re^{-ct}-1\},\qquad \theta:=\frac{\log r}{c}.
\]
We write $Q_r=Q_r(x_0)$ and use the same constant $c$ in defining $Q_\rho$ for $1<\rho<r$. Given $f\colon Q_r\cap\{t>0\}\to\R$, we consider the equation
\begin{equation}\label{eq:special-b}
  \partial_t u+H(x,|\nabla u|)=f(x,t)
  \qquad\text{in }Q_r\cap\{t>0\}.
\end{equation}

The following result shows that the ordering of a subsolution and a supersolution on $B$ at the initial time is preserved in $Q_r$ without imposing any condition on the lateral boundary.

\begin{lem}[Local comparison]\label{lem:local-comparison}
Let $(\X,d)$ be a complete geodesic space and assume that $H$ satisfies either \emph{(E)} or \emph{(S)}. Let $x_0\in\X$, $r>1$ and $\lambda\geq0$, and let $B$, $c$, $\theta$ and
$Q_r$ be as above. Suppose that $f$ is bounded and uniformly continuous on $Q_r\cap(\X\times[\alpha,\beta])$ for every $0<\alpha<\beta<\theta$.

Let $u_1$ and $u_2$ be bounded slope-based sub- and supersolutions of \eqref{eq:special-b}, respectively. Assume further that the following conditions hold.
\begin{enumerate}
\item[\textup{(i)}] For every $(x,t),(y,t)\in Q_r$ with $t>0$,
\begin{equation}\label{eq:spatial_Lip_u2}
  |u_2(x,t)-u_2(y,t)|\leq\lambda d(x,y).
\end{equation}

\item[\textup{(ii)}] There exist uniformly continuous functions $g_1,g_2\colon B\to\R$ such that
\begin{equation}\label{eq:comparison-initial-traces}
  \lim_{\eta\to0^+}
  \sup_{\substack{(x,t)\in Q_r\\0<t<\eta}}
  \bigl((u_1(x,t)-g_1(x))_+
  +(g_2(x)-u_2(x,t))_+\bigr)=0.
\end{equation}
\end{enumerate}
If $g_1\leq g_2$ on $B$, then $u_1\leq u_2$ in $Q_r$, where we set $u_i(x,0)=g_i(x)$ for $x\in B$ and $i=1,2$.
\end{lem}

\begin{proof}
We adapt the argument of \cite[Theorem~3.5]{GaS} to the present setting. Since the viscosity inequalities are assumed only in $Q_r\cap\{t>0\}$, we first construct suitable sub- and
supersolutions that allow us to carry out the comparison argument in a smaller domain.

\medskip
\noindent
\textit{Step 1.} We first make use of the spatial Lipschitz continuity of $u_2$ to reduce the problem to the case where $H$ is Lipschitz continuous in its second variable, uniformly for $x\in B$. To this end, we set
\begin{equation}\label{eq:loc_comp1}
  H_\lambda(x,p):=H(x,p_\lambda),\qquad
  p_\lambda:=\min\{\max\{p,0\},\lambda\},
  \qquad p\in\R.
\end{equation}
By \eqref{eq:comparison-H-Lipschitz}, we have
\begin{equation}\label{eq:truncated-H-Lipschitz}
  |H_\lambda(x,p)-H_\lambda(x,q)|\leq c|p-q|,
  \qquad x\in B,\quad p,q\in\R.
\end{equation}
We claim that $u_1$ and $u_2$ are still a slope-based subsolution and supersolution, respectively, of \eqref{eq:special-b} with $H$ replaced by $H_\lambda$.

Indeed, the subsolution property of $u_1$ follows immediately from the fact that $H_\lambda\leq H$. To verify the supersolution property of $u_2$, let $\psi=\psi_1+\psi_2\in\overline\C$ touch
$u_2$ from below at $z=(x,t)\in Q_r$ with $t>0$. We may assume that $u_2(z)=\psi(z)$. By \eqref{eq:spatial_Lip_u2}, for all $(y,s)$ sufficiently close to $(x,t)$, we have
\begin{equation}\label{eq:loc_comp2}
  u_2(y,s)\geq u_2(x,s)-\lambda d(x,y)
  \geq\psi(x,s)-\lambda d(x,y).
\end{equation}
Next, by setting $\eta_1(y,s):=\psi(x,s),\ \eta_2(y,s):=-\lambda d(x,y)$, we see from \eqref{eq:loc_comp2} that $\eta=\eta_1+\eta_2\in\overline\C$ also touches $u_2$ from below at $(x,t)$. Moreover,
\[
  \partial_t\eta(z)=\partial_t\psi(z),\qquad
  |\nabla\eta_1|(z)=0,\qquad|\nabla\eta_2|^*(z)\leq\lambda.
\]
Applying \eqref{slope_super_gen} to both $\psi$ and $\eta$ and writing $p:=|\nabla\psi_1|(z)+|\nabla\psi_2|^*(z)$, we obtain by the monotonicity of $H(x,\cdot)$ that
\[
    f(z)\leq\partial_t\psi(z)+\min\{H(x,p),H(x,\lambda)\}=\partial_t\psi(z)+H_\lambda(x,p).
\]
This proves our claim.

\medskip
\noindent
\textit{Step 2.}
Suppose by contradiction that there exists $\hat z=(\hat x,\hat t)\in Q_r$ with $\hat t>0$ such that
\[
  u_1(\hat z)>u_2(\hat z).
\]
Let us write $\zeta(x,t):=e^{ct}(1+d(x,x_0))$ for $(x,t)\in\X\times[0,\theta]$. Since $Q_r=\{(x,t)\in\X\times[0,\theta):\zeta(x,t)<r\}$, we may choose $1<r'<\rho<r$ such that $\hat z\in Q_{r'}$. We further set
\[
  D_\rho:=\{(x,t)\in\X\times[0,\theta]:\zeta(x,t)\leq\rho\}.
\]
Clearly, $Q_{r'}\subset D_\rho\subset Q_r$.

In order to compare $u_1$ and $u_2$ in $Q_{r'}$ without prescribing their values on the lateral boundary of $D_\rho$, we modify both functions outside $Q_{r'}$ while preserving their respective viscosity inequalities. For this purpose, we consider
\[
  \phi(x,t):=A\bigl[(\zeta(x,t)-r')_+\bigr]^2,
  \qquad (x,t)\in\X\times[0,\theta],
\]
where $A>0$ is to be determined. Since $d(\cdot,x_0)$ is $1$-Lipschitz and $\zeta(x,t)\geq e^{ct}$, we have
\[
  |\nabla\phi|^*(x,t)\leq 2Ae^{ct}(\zeta(x,t)-r')_+
\]
and therefore
\begin{equation}\label{eq:comparison-barrier}
  \partial_t\phi(x,t)=2Ac\zeta(x,t)(\zeta(x,t)-r')_+\geq c|\nabla\phi|^*(x,t).
\end{equation}

We now define $U_1:=u_1-\phi,\  U_2:=u_2+\phi$ in $Q_r$. By \eqref{eq:comparison-initial-traces} and the continuity of $g_1$ and $g_2$, the extensions of $u_1$ and $u_2$ to $t=0$ are
upper and lower semicontinuous, respectively. Moreover, taking $C>0$ such that $|u_i|\leq C$ in
$Q_r\cap\{t>0\}$ for $i=1,2$, we deduce from \eqref{eq:comparison-initial-traces} and $g_1\leq g_2$ that
\[
  -C\leq\limsup_{t\to0^+}u_1(x,t)
  \leq g_1(x)\leq g_2(x)
  \leq\liminf_{t\to0^+}u_2(x,t)\leq C
\]
for every $x\in B$. We now choose $A>0$ sufficiently large so that $A(\rho-r')^2>2C$. Since $\phi$ vanishes in $Q_{r'}$, we clearly have $U_i=u_i$ in $Q_{r'}$ for $i=1,2$. On the other hand, for any $z,w\in D_\rho$ satisfying $\max\{\zeta(z),\zeta(w)\}=\rho$, we have
\[
  \phi(z)+\phi(w)\geq A(\rho-r')^2.
\]
It follows that
\begin{equation}\label{eq:local_eq1}
    U_1(z)-U_2(w)=u_1(z)-u_2(w)-\phi(z)-\phi(w)\leq 2C-A(\rho-r')^2<0.
\end{equation}

\medskip
\noindent
\textit{Step 3.} We next show that $U_1$ and $U_2$ are still a slope-based subsolution and supersolution, respectively, of
\[
  \partial_t u+H_\lambda(x,|\nabla u|)=f(x,t)
  \qquad\text{in }Q_r\cap\{t>0\}.
\]

Suppose first that $\psi=\psi_1+\psi_2\in\underline\C$ touches $U_1$ from above at $z=(x,t)\in Q_r$ with $t>0$. Then $\psi_1+(\psi_2+\phi)$ touches $u_1$ from above at the same point. Since $\phi$ is locally Lipschitz with continuous time derivative, we have $\psi_1+(\psi_2+\phi)\in\underline\C$.
Writing
\[
  p_1:=|\nabla\psi_1|(z),\qquad p_2:=|\nabla\psi_2|^*(z),
\]
we obtain from the subsolution property of $u_1$ that
\[
  \partial_t\psi(z)+\partial_t\phi(z)
  +H_\lambda\bigl(x,p_1-|\nabla(\psi_2+\phi)|^*(z)\bigr)\leq f(z).
\]
On the other hand, since
\[
  |\nabla(\psi_2+\phi)|^*(z)\leq p_2+|\nabla\phi|^*(z),
\]
it follows from the monotonicity of $H_\lambda(x,\cdot)$ and \eqref{eq:truncated-H-Lipschitz} that
\[
  \begin{aligned}
    \partial_t\psi(z)+H_\lambda(x,p_1-p_2)
    &\leq\partial_t\psi(z)
      +H_\lambda\bigl(x,p_1-p_2-|\nabla\phi|^*(z)\bigr)
      +c|\nabla\phi|^*(z)\\
    &\leq f(z)-\partial_t\phi(z)+c|\nabla\phi|^*(z)\leq f(z),
  \end{aligned}
\]
where we have used \eqref{eq:comparison-barrier} in the last inequality.

Similarly, if $\psi=\psi_1+\psi_2\in\overline\C$ touches $U_2$ from below at $z$, then $\psi_1+(\psi_2-\phi)\in\overline\C$ touches $u_2$ from below at $z$. Using the same notation as above and noting that
\[
  |\nabla(\psi_2-\phi)|^*(z)\leq p_2+|\nabla\phi|^*(z),
\]
we deduce from the supersolution property of $u_2$ that
\[
  \begin{aligned}
\partial_t\psi(z)+H_\lambda(x,p_1+p_2)
    &\geq\partial_t\psi(z)
      +H_\lambda\bigl(x,p_1+p_2+|\nabla\phi|^*(z)\bigr)
      -c|\nabla\phi|^*(z)\\
    &\geq f(z)+\partial_t\phi(z)-c|\nabla\phi|^*(z)\geq f(z).
  \end{aligned}
\]
This proves the desired viscosity inequalities for $U_1$ and $U_2$.

\medskip
\noindent
\textit{Step 4.}
Since $\hat z\in Q_{r'}$, we have $U_1(\hat z)-U_2(\hat z)=u_1(\hat z)-u_2(\hat z)>0$. We may therefore take $\mu>0$ sufficiently small so that
\[
  m:=U_1(\hat z)-U_2(\hat z)-\mu\hat t>0.
\]
For $\varepsilon>0$ and $z=(x,t)$, $w=(y,s)\in D_\rho$, we consider
\begin{equation}\label{eq:comparison-doubling}
  \Phi_\varepsilon(z,w):=U_1(x,t)-U_2(y,s)
  -\frac{d(x,y)^2+(t-s)^2}{2\varepsilon}-\mu t.
\end{equation}
In particular,
\[
  \sup_{D_\rho\times D_\rho}\Phi_\varepsilon
  \geq\Phi_\varepsilon(\hat z,\hat z)=m.
\]

Since $D_\rho$ need not be compact, the supremum of $\Phi_\varepsilon$ may not be attained. We therefore make use of the variational principle in \cite[Lemma~2.9]{GaS}. Indeed, $\Phi_\varepsilon$ is upper semicontinuous and bounded above on the closed bounded set $D_\rho\times D_\rho$. Applying \cite[Lemma~2.9]{GaS} with the sum metric on $\X\times\X$ and the two time variables in $\R^2$, we obtain $\bar z=(\bar x,\bar t)$, $\bar w=(\bar y,\bar s)\in D_\rho$ and $a_\varepsilon,b_\varepsilon\in\R$ with $|a_\varepsilon|,|b_\varepsilon|\leq\varepsilon$ such that
\begin{equation}\label{eq:comparison-perturbation}
  \Phi_\varepsilon(z,w)-\varepsilon\bigl(d(x,\bar x)+d(y,\bar y)\bigr)
  +a_\varepsilon t+b_\varepsilon s
\end{equation}
attains its maximum over $D_\rho\times D_\rho$ at $(\bar z,\bar w)$ and
\begin{equation}\label{eq:comparison-maximum}
  \Phi_\varepsilon(\bar z,\bar w)
  >\sup_{D_\rho\times D_\rho}\Phi_\varepsilon-\varepsilon\geq m-\varepsilon.
\end{equation}
Here and below, we omit the dependence of $\bar z$ and $\bar w$ on $\varepsilon$ for simplicity of notation.

We claim that $\bar z,\bar w\in Q_\rho\cap\{t>0\}$ for all sufficiently small $\varepsilon>0$. Indeed, taking $0<\varepsilon<m/2$, we obtain from \eqref{eq:comparison-maximum} that
\[
  U_1(\bar z)-U_2(\bar w) \geq\Phi_\varepsilon(\bar z,\bar w)>\frac{m}{2}.
\]
It follows from \eqref{eq:local_eq1} that $\zeta(\bar z)<\rho$ and $\zeta(\bar w)<\rho$.
Moreover, since $U_1\leq C$ and $U_2\geq-C$, we deduce from \eqref{eq:comparison-doubling} that
\begin{equation}\label{eq:comparison-proximity}
  d(\bar x,\bar y)^2+(\bar t-\bar s)^2\leq4C\varepsilon.
\end{equation}

It remains to show that both $\bar t$ and $\bar s$ are bounded away from zero as $\varepsilon\to0^+$. Suppose otherwise. In view of \eqref{eq:comparison-proximity}, we may assume, by passing to a subsequence if necessary, that $\bar t,\bar s\to0$. By \eqref{eq:comparison-initial-traces} and the fact that $\phi\geq0$, we have
\[
\frac{m}{2}<U_1(\bar z)-U_2(\bar w)\leq u_1(\bar z)-u_2(\bar w)\leq g_1(\bar x)-g_2(\bar y)+o(1)\leq g_1(\bar x)-g_1(\bar y)+o(1),
\]
where the last inequality follows from $g_1\leq g_2$ on $B$. Since $d(\bar x,\bar y)\to0$ by
\eqref{eq:comparison-proximity}, the uniform continuity of $g_1$ yields a contradiction. Consequently, there exists $\delta>0$ such that
\begin{equation}\label{eq:comparison-interior-time}
  0<\delta\leq\bar t,\bar s \leq\frac{\log\rho}{c}<\theta
\end{equation}
for all sufficiently small $\varepsilon>0$.

\medskip
\noindent
\textit{Step 5.}
We are now in a position to apply the viscosity inequalities for $U_1$ and $U_2$ obtained in Step~3. By the maximum property of \eqref{eq:comparison-perturbation} at $(\bar z,\bar w)$, the functions
\[
  \begin{aligned}
    \psi(x,t)
    &:=\frac{d(x,\bar y)^2+(t-\bar s)^2}{2\varepsilon}
      +\varepsilon d(x,\bar x)+(\mu-a_\varepsilon)t,\\
    \varphi(y,s)
    &:=-\frac{d(\bar x,y)^2+(\bar t-s)^2}{2\varepsilon}
      -\varepsilon d(y,\bar y)+b_\varepsilon s
  \end{aligned}
\]
touch $U_1$ from above at $\bar z$ and $U_2$ from below at $\bar w$, respectively, up to the addition of constants.

Recall that the local slope of the squared distance to a fixed point agrees with its subslope, while the local slope of its negative agrees with its superslope. Thus, taking
\[
  \psi_1(x,t):=\frac{d(x,\bar y)^2}{2\varepsilon},\qquad\varphi_1(y,s):=-\frac{d(\bar x,y)^2}{2\varepsilon},
\]
and setting $\psi_2=\psi-\psi_1$ and $\varphi_2=\varphi-\varphi_1$, we have
$\psi\in\underline\C$ and $\varphi\in\overline\C$. Moreover,
\[
  |\nabla\psi_1|(\bar z)
  =|\nabla\varphi_1|(\bar w)
  =\frac{d(\bar x,\bar y)}{\varepsilon},\quad \text{and}\quad |\nabla\psi_2|^*(\bar z)\leq\varepsilon,\quad
  |\nabla\varphi_2|^*(\bar w)\leq\varepsilon.
\]
Next, by writing $p:=\frac{d(\bar x,\bar y)}{\varepsilon}$ and $\alpha:=\frac{\bar t-\bar s}{\varepsilon}$, we obtain from \eqref{slope_sub_gen}, \eqref{slope_super_gen} and the monotonicity of $H_\lambda$ in its second variable that
\begin{equation}\label{eq:comparison-viscosity}
  \begin{aligned}
    \alpha+\mu-a_\varepsilon+H_\lambda(\bar x,p-\varepsilon)
    &\leq f(\bar z),\\
    \alpha+b_\varepsilon+H_\lambda(\bar y,p+\varepsilon)
    &\geq f(\bar w).
  \end{aligned}
\end{equation}
Subtracting the second inequality in \eqref{eq:comparison-viscosity} from the first and using \eqref{eq:truncated-H-Lipschitz}, we deduce that
\begin{equation}\label{eq:comparison-final}
  \begin{aligned}
    \mu
    &\leq f(\bar z)-f(\bar w)
       +H_\lambda(\bar y,p+\varepsilon)
       -H_\lambda(\bar x,p-\varepsilon)
       +a_\varepsilon+b_\varepsilon\\
    &\leq f(\bar z)-f(\bar w)
       +H_\lambda(\bar y,p)-H_\lambda(\bar x,p)
       +2(1+c)\varepsilon.
  \end{aligned}
\end{equation}

In view of \eqref{eq:comparison-proximity} and \eqref{eq:comparison-interior-time}, the uniform continuity assumption on $f$ implies that
\[
  f(\bar z)-f(\bar w)\ \to\ 0
  \qquad\text{as }\varepsilon\to0^+.
\]
On the other hand, although $p$ may be unbounded as $\varepsilon\to0^+$, we have $0\leq p_\lambda\leq\lambda$ by \eqref{eq:loc_comp1}. It then follows from (E) or (S)(ii) that
\[
    |H_\lambda(\bar y,p)-H_\lambda(\bar x,p)|=|H(\bar y,p_\lambda)-H(\bar x,p_\lambda)|\ \to\ 0
    \qquad\text{as }\varepsilon\to0^+.
\]
Thus, letting $\varepsilon\to0^+$ in \eqref{eq:comparison-final}, we obtain $\mu\leq0$, a contradiction. This completes the proof.
\end{proof}

In case (E), the constant $c$ in Lemma~\ref{lem:local-comparison} can be chosen independently of the spatial Lipschitz constant of the supersolution. The following example shows that this is no longer the case in general under (S).

\begin{example}
Let $\X=\R$ and $H(p)=p^2/2$. For any fixed $c\geq1$, we consider the domain $Q_2(0)$ given by
\[
  Q_2(0)=\left\{(x,t)\in\R\times
  \left[0,\frac{\log 2}{c}\right):
  |x|<2e^{-ct}-1\right\}.
\]
For $\lambda>0$, let
\[
  u_1(x,t)=0,\qquad
  u_2(x,t)=\lambda(1-x)-\frac{\lambda^2}{2}t.
\]
Both $u_1$ and $u_2$ are bounded classical solutions of
\[
  \partial_t u+\frac{1}{2}|u_x|^2=0 \qquad\text{in }Q_2(0)\cap\{t>0\},
\]
and the spatial Lipschitz constant of $u_2$ is $\lambda$. Clearly, at the initial time, we have
\[
  u_1(x,0)=0<\lambda(1-x)=u_2(x,0) \qquad\text{for all }x\in(-1,1).
\]
On the other hand, since
\[
  u_2(0,t)-u_1(0,t)=\lambda\left(1-\frac{\lambda t}{2}\right),
\]
taking $\lambda>2c/\log 2$, we obtain
\[
  u_2(0,t)<u_1(0,t) \qquad\text{for }\frac{2}{\lambda}<t<\frac{\log 2}{c}.
\]
Thus, the initial ordering of $u_1$ and $u_2$ is no longer preserved in $Q_2(0)$.
\end{example}

We are now ready to apply Lemma~\ref{lem:local-comparison} to obtain short-time estimates for slope-based sub- and supersolutions of \eqref{eq:radial-HJ}. For this purpose, we fix the spatial argument of $H$ at $x$ and take $u(\cdot,t-h)$ as the initial value on a ball about $x$. The local Lipschitz continuity of $u$ enables us to choose the constant $c$ in Lemma~\ref{lem:local-comparison} uniformly for $(x,t)$ in a neighborhood of any given point. Together with the continuity assumptions on $H$ and $f$, this allows us to obtain the following one-sided estimates for $u(x,t)-K_h[u](x,t)$ uniformly in the same neighborhood. Such uniformity will be particularly important in the proof of superoptimality in Section~\ref{sec:optimality}.

\begin{prop}[Short-time estimates]\label{prop:frozen-estimates}
Let $(\X,d)$ be a complete geodesic space and $T>0$. Assume that $H$ satisfies either \emph{(E)} or \emph{(S)} and that $f\in C(\X_T)$ is bounded below and locally uniformly continuous. Let $u\in S(\X_T)$ be bounded.

For every $(x_0,t_0)\in\X_T$, there exist $r>0$, $0<h_0<t_0-r$ and a modulus of continuity $\omega$ such that
\[
  Q':=B_r(x_0)\times(t_0-r,t_0+r)\subset\X_T
\]
and the following estimates hold for all $(x,t)\in Q'$ and $0<h<h_0$.
\begin{enumerate}
\item[\textup{(i)}] If $u$ is a slope-based subsolution of \eqref{eq:radial-HJ}, then
\begin{equation}\label{eq:comparison-action-upper}
  \frac{u(x,t)-K_h[u](x,t)}{h}\leq f(x,t)+\omega(h).
\end{equation}

\item[\textup{(ii)}] If $u$ is a slope-based supersolution of \eqref{eq:radial-HJ}, then
\begin{equation}\label{eq:comparison-action-lower}
  \frac{u(x,t)-K_h[u](x,t)}{h}\geq f(x,t)-\omega(h).
\end{equation}
\end{enumerate}
\end{prop}

\begin{proof} \textit{Step 1.}
Fix $(x_0,t_0)\in\X_T$ and choose $r>0$ sufficiently small so that $u$ is $\lambda$-Lipschitz for some $\lambda>0$ on
\[
  Q:=B_{2r}(x_0)\times[t_0-2r,t_0+2r]\subset\X_T.
\]
Taking $k\geq0$ such that $u\in S_k(\X_T)$, we set $v=u+kt$. Since $K_h[v](x,t)=K_h[u](x,t)+k(t-h)$, applying Lemma~\ref{lem:local} to $v$ and decreasing $r$ if necessary, we obtain
\begin{equation}\label{eq:operator-Lambda-localization}
  K_h[u](x,t)=\inf_{d(x,y)\leq ch}
  \left\{u(y,t-h)+hL\left(x,\frac{d(x,y)}{h}\right)\right\}
\end{equation}
for all $(x,t)\in Q'$ and $0<h<h_*$ with some $c\geq1$ and $0<h_*<t_0-r$.

Increasing $c$ if necessary, we may assume that both \eqref{eq:action-finite-speed} and
\eqref{eq:comparison-H-Lipschitz} hold with the same constant $c$ for all $\xi\in B:=B_{2r}(x_0)$.

\medskip
\noindent
\textit{Step 2.} In order to apply Lemma~\ref{lem:local-comparison} at time $h$ using $u(\cdot,t-h)$ as the initial datum, we choose a domain $Q_{r_h}(x)$ containing $(x,h)$ whose initial ball contains $\overline B_{ch}(x)$. For this purpose, we take $r_h=e^{2ch}$ and note that, for $0<h<1$,
\begin{equation}\label{eq:uniform-cone-size}
  ch<r_h-1\leq C_ch,\qquad
  C_c:=2ce^{2c},\qquad \frac{\log r_h}{c}=2h.
\end{equation}
Moreover, writing $D_h:=\overline B_{r_h-1}(x)$, we have
\[
  \bar d\bigl((y,t-h+s),(x,t)\bigr)
  =\max\{d(x,y),|s-h|\}\leq C_ch
\]
for all $(y,s)\in D_h\times[0,2h)$. Hence, taking $0<h_0<\min\{1,h_*,r/C_c\}$, we have $(y,t-h+s)\in Q$ for every $(x,t)\in Q'$ and $0<h<h_0$.

Fix such $(x,t)$ and $h$. In order to apply Proposition~\ref{prop:constant-source-solutions}, we extend $u(\cdot,t-h)$ from $D_h$ to a bounded $\lambda$-Lipschitz function $g_h$ on $\X$ by setting
\[
  g_h(y):=\min\left\{
  \sup_{\xi\in D_h}u(\xi,t-h),
  \inf_{\xi\in D_h}\{u(\xi,t-h)+\lambda d(y,\xi)\}
  \right\}.
\]
Since $g_h=u(\cdot,t-h)$ on $\overline B_{ch}(x)\subset D_h$, it follows from \eqref{eq:action-finite-speed} and \eqref{eq:operator-Lambda-localization} that
\begin{equation}\label{eq:extended-action-agreement}
  K_h^x[g_h](x)=K_h[u](x,t).
\end{equation}

\medskip
\noindent
\textit{Step 3.} For $(x,t)\in Q'$ and $0<h<h_0$, we next consider
\[
  u_h(y,s):=u(y,t-h+s),\qquad (y,s)\in D_h\times[0,2h).
\]
Let $\sigma$ be a modulus of continuity of $f$ on $Q$. By (E) or (S)(ii), there also exists a modulus of continuity $\rho$ such that
\begin{equation}\label{eq:bounded-slope-H-modulus}
  |H(y,p)-H(x,p)|\leq\rho(d(x,y)), \qquad x,y\in B,\quad 0\leq p\leq\lambda.
\end{equation}
In view of Step~2, we have
\begin{equation}\label{eq:frozen-source-limits}
  |f(y,t-h+s)-f(x,t)|\leq\sigma(C_ch), \qquad (y,s)\in Q_{r_h}(x).
\end{equation}

We next show that $u_h$ is a slope-based subsolution in \textup{(i)} and a slope-based supersolution in \textup{(ii)} of
\[
  \partial_s w+F_x(|\nabla w|)=b_\pm \qquad\text{in }Q_{r_h}(x)\cap\{s>0\},
\]
respectively, where
\begin{equation}\label{eq:frozen-constant-source}
  b_\pm:=f(x,t)\pm\omega(h),\qquad \omega(h):=\sigma(C_c h)+\rho(C_c h).
\end{equation}

Suppose that $\psi=\psi_1+\psi_2\in\underline\C$ touches $u_h$ from above at $(y,s)\in Q_{r_h}(x)$ with $s>0$. Let
\[
  \alpha:=\partial_s\psi(y,s),\qquad
  p_1:=|\nabla\psi_1|(y,s),\qquad
  p_2:=|\nabla\psi_2|^*(y,s).
\]
By the Lipschitz continuity of $u_h$, we have
\[
  \psi_1(y,s)-\psi_1(y',s) \leq\lambda d(y,y')+\psi_2(y',s)-\psi_2(y,s)
\]
for all $y'$ near $y$. It follows that $p_1=|\nabla^-\psi_1|(y,s)\leq\lambda+p_2$. Since $(p_1-p_2)_+\leq\lambda$, we deduce from \eqref{slope_sub_gen}, \eqref{eq:bounded-slope-H-modulus} and \eqref{eq:frozen-source-limits} that
\begin{equation}\label{eq:frozen-subsolution-inequality}
  \alpha+F_x(p_1-p_2)\leq f(y,t-h+s)+\rho(C_c h)\leq b_+.
\end{equation}

Suppose next that $\psi=\psi_1+\psi_2\in\overline\C$ touches $u_h$ from below at $(y,s)$, with $\alpha$, $p_1$ and $p_2$ as above. Arguing as in Step~1 of the proof of Lemma~\ref{lem:local-comparison}, we obtain
\[
  \alpha+H(y,p)\geq f(y,t-h+s), \qquad p:=\min\{p_1+p_2,\lambda\}.
\]
Hence, by the monotonicity of $F_x$ and the same estimates as above, we have
\begin{equation}\label{eq:frozen-supersolution-inequality}
  \alpha+F_x(p_1+p_2)\geq\alpha+F_x(p) \geq f(y,t-h+s)-\rho(C_c h)\geq b_-.
\end{equation}

\medskip
\noindent
\textit{Step 4.} By Proposition~\ref{prop:constant-source-solutions}, the functions
\[
  w_\pm(y,s):=K_s^x[g_h](y)+b_\pm s, \qquad (y,s)\in\X\times[0,2h),
\]
are bounded slope-based solutions of \eqref{eq:constant-source} with $\xi=x$ and $b=b_\pm$, respectively. Moreover, by \eqref{eq:semigroup-regularity} and Step~2, both $w_\pm$ and $u_h$ are $\lambda$-Lipschitz in space on $Q_{r_h}(x)$. Since $u_h(\cdot,0)=g_h$ on $D_h$, we obtain from \eqref{eq:action-initial-trace} and the Lipschitz continuity of $u_h$ that
\[
  |w_\pm(y,s)-g_h(y)|\leq (|b_\pm|+F_x(\lambda))s,\qquad |u_h(y,s)-g_h(y)|\leq\lambda s
\]
for all $(y,s)\in Q_{r_h}(x)$.

In view of \eqref{eq:frozen-subsolution-inequality} and \eqref{eq:frozen-supersolution-inequality}, we may now apply Lemma~\ref{lem:local-comparison} to $u_h$ and $w_+$ in case \textup{(i)} and to $w_-$ and $u_h$ in case \textup{(ii)}. Evaluating at $(x,h)$ and using
\eqref{eq:extended-action-agreement}, we obtain
\[
  \begin{aligned}
    u(x,t)=u_h(x,h)&\leq w_+(x,h)=K_h[u](x,t)+hb_+
      &&\text{in case \textup{(i)}},\\
    u(x,t)=u_h(x,h)&\geq w_-(x,h)=K_h[u](x,t)+hb_-
      &&\text{in case \textup{(ii)}}.
  \end{aligned}
\]
Finally, by recalling \eqref{eq:frozen-constant-source}, we conclude that
\eqref{eq:comparison-action-upper} and \eqref{eq:comparison-action-lower} hold with the same $h_0$ and modulus of continuity $\omega$ throughout $Q'$.
\end{proof}


\section{Equivalence of subsolutions}\label{sec:equivalence}

In this section, we prove the equivalence of the three notions of subsolution in Theorem~\ref{thm:intro-main-equivalence}. We first derive the Monge subsolution inequality from suboptimality along admissible curves and then show that every Monge subsolution is a slope-based subsolution. To recover suboptimality along arbitrary Lipschitz curves for any slope-based subsolution, we use the upper estimate in Proposition~\ref{prop:frozen-estimates}.

For the first implication, it suffices to assume that \eqref{eq:suboptimality} holds locally along curves in $\mathcal A_x^c(h)$. This observation will also be useful for the proof of Proposition~\ref{prop:curve-class-equivalence} in Section~\ref{sec:optimality}. In the superlinear case, we adapt the argument in \cite{LW} and use Lemma~\ref{lem:local} to obtain a uniform bound on the speed of the geodesics under consideration. 

\begin{prop}[From suboptimality to Monge subsolutions]
\label{prop:sub-curve-Monge}
Let $(\X,d)$ be a complete geodesic space and let $T>0$. Suppose that $H$ satisfies either \emph{(E)} or \emph{(S)} and that $f\in C(\X_T)$ is bounded below and locally uniformly
continuous. Let $u\in S(\X_T)$ be bounded. Assume that for every $z=(x,t)\in\X_T$ and every $c>0$, there exists $\tau_0\in(0,t)$ such that
\begin{equation}\label{eq:suboptimality1}
  u(x,t)\leq u(\gamma(h),t-h)+A_z(\gamma;h)  
\end{equation}
for all $0<h\leq\tau_0$ and all $\gamma\in\mathcal A_x^c(h)$. Then $u$ is a Monge subsolution of \eqref{eq:radial-HJ}. In particular, every bounded local curve-based subsolution $u\in S(\X_T)$ of \eqref{eq:radial-HJ} is a Monge subsolution of \eqref{eq:radial-HJ}.
\end{prop}

\begin{proof}
Let $z=(x,t)\in\X_T$ and choose $k\geq0$ such that $u\in S_k(\X_T)$ and $f_k=f+k\geq0$. Since $v(y,s)=u(y,s)+ks$ is locally Lipschitz, we may take $0<r<\min\{t,T-t\}$ so that $v$ is $\lambda$-Lipschitz on $Q:=B_r(x)\times(t-r,t+r)$ for some $\lambda>0$. In view of \eqref{eq:DL-Monge-operator}, it suffices to show that
\[
  v(x,t)\leq K_h[v](x,t)+hf_k(x,t)+o(h) \qquad\text{as }h\to0^+.
\]
By Lemma~\ref{lem:local}, there exists $c\geq1$ such that
\begin{equation}\label{s-M:eq1}
  K_h[v](x,t)=\inf_{d(x,y)\leq ch}
  \left\{v(y,t-h)+hL\left(x,\frac{d(x,y)}{h}\right)\right\}  
\end{equation}
for all sufficiently small $h>0$. In case (E), we may further assume that $c\geq a(x)$.

For this choice of $c$, let $\tau_0$ be as in the assumption. Decreasing $\tau_0$ if necessary, we may assume that $c\tau_0<r$ and that the formula \eqref{s-M:eq1} holds for $0<h\leq\tau_0$. Next, by rewriting \eqref{eq:suboptimality1} in terms of $v$, we have
\begin{equation}\label{eq:sub-curve-shift}
  v(x,t)\leq v(\gamma(h),t-h)+A_z(\gamma;h)+kh,
  \qquad 0<h\leq\tau_0,\quad \gamma\in\mathcal A_x^c(h).
\end{equation}
Since $\bar d((\gamma(s),t-s),(x,t))\leq ch$ for $0\leq s\leq h$, we have
\[
  |f_k(\gamma(s),t-s)-f_k(x,t)|\leq\sigma(ch),
\]
where $\sigma$ is a modulus of continuity of $f_k$ on $Q$.

Suppose first that (S) holds. For each $y$ with $d(x,y)\leq ch$, let $\gamma$ be a geodesic joining $x$ to $y$ in time $h$ with constant speed $q:=|\gamma'|=d(x,y)/h$. By Remark~\ref{rmk:L-regularity}, $L$ is finite and uniformly continuous on $B_r(x)\times[0,c]$. Hence $\gamma\in\mathcal A_x^c(h)$. Denoting by $\rho_c$ a modulus of continuity of $L$ on this set, we have
\begin{equation}\label{eq:geodesic-action-bound}
  A_z(\gamma;h)+kh \leq h\bigl(L(x,q)+f_k(x,t)+\rho_c(ch)+\sigma(ch)\bigr).
\end{equation}
Substituting \eqref{eq:geodesic-action-bound} into \eqref{eq:sub-curve-shift} and taking the infimum over $d(x,y)\leq ch$, we obtain
\begin{equation}\label{eq:optimality-sub-verification}
  \frac{v(x,t)-K_h[v](x,t)}{h} \leq f_k(x,t)+\rho_c(ch)+\sigma(ch).
\end{equation}

In case (E), a geodesic from $x$ to $y$ with $d(x,y)\leq a(x)h$ need not be admissible. For instance, if $a(x)=x^2$ on $[1,\infty)$ as in Example~\ref{ex:full-time-superoptimality}, the geodesic $\gamma(s)=2-4s$ for $0\leq s\leq h<1/4$ has speed $a(2)$, which exceeds $a(\gamma(s))$ for every $s>0$.

To overcome this difficulty, we shorten the geodesic, if necessary, to make it admissible. In view of the local Lipschitz continuity of $v$, it suffices to show that the
resulting change in the endpoint is of order $o(h)$. Let $\rho_a$ be a modulus of continuity
of $a$ on $B_r(x)$ and put $\eta_h=\rho_a(ch)$. For each $y$ with $d(x,y)\leq a(x)h$, we choose $y'$ on a geodesic joining $x$ to $y$ such that
\[
  d(x,y')=\min\{d(x,y),(a(x)-\eta_h)_+h\}.
\]
Since $d(x,y)\leq a(x)h$, it follows that
\begin{equation}\label{eq:sub-shortened-endpoint}
  d(y',y)=d(x,y)-d(x,y') \leq h\eta_h=o(h) \qquad\text{as }h\to0^+.
\end{equation}
Let $\gamma$ join $x$ to $y'$ along this geodesic in time $h$ at constant speed $q:=|\gamma'|=d(x,y')/h$. Since $d(x,\gamma(s))\leq ch$, we have
\begin{equation}\label{eq:sub-shortened-speed}
  q\leq(a(x)-\eta_h)_+\leq a(\gamma(s)), \qquad 0\leq s\leq h.
\end{equation}
It follows from \eqref{eq:eikonal-L} that $L(\gamma(s),q)=0$ throughout $[0,h]$ and hence $\gamma\in\mathcal A_x^c(h)$. By \eqref{eq:sub-curve-shift}, \eqref{eq:sub-shortened-endpoint}
and the Lipschitz continuity of $v$ on $Q$, we obtain
\[
    v(x,t)\leq v(y',t-h)+\int_0^h f_k(\gamma(s),t-s)\,ds\leq v(y,t-h)+h\bigl(f_k(x,t)+\sigma(ch)+\lambda\eta_h\bigr).
\]
Taking the infimum over $d(x,y)\leq a(x)h$ and using \eqref{eq:eikonal-K}, we obtain
\begin{equation}\label{eq:optimality-sub-verification-E}
  \frac{v(x,t)-K_h[v](x,t)}{h} \leq f_k(x,t)+\sigma(ch)+\lambda\rho_a(ch).
\end{equation}
Finally, since the error terms in \eqref{eq:optimality-sub-verification} and
\eqref{eq:optimality-sub-verification-E} tend to zero as $h\to0^+$, we conclude from \eqref{eq:DL-Monge-operator} that $|D_L^-v|(x,t)\leq f_k(x,t)$ in both cases.
\end{proof}

We next derive the slope-based subsolution inequality from the Monge subsolution inequality. As in \cite{LW}, we utilize the equality $|\nabla^-\psi_1|=|\nabla\psi_1|$ for a test function
$\psi=\psi_1+\psi_2\in\underline\C$ to obtain a lower bound for $|D_L^-v|$ at the touching point.

\begin{prop}[From Monge to slope-based subsolutions]\label{prop:sub-Monge-slope}
Let $(\X,d)$ be a complete geodesic space and let $T>0$. Suppose that $H$ satisfies either \emph{(E)} or \emph{(S)} and that $f\in C(\X_T)$ is bounded below. Then every Monge subsolution
of \eqref{eq:radial-HJ} is a slope-based subsolution of \eqref{eq:radial-HJ}.
\end{prop}

\begin{proof}
Let $u$ be a Monge subsolution of \eqref{eq:radial-HJ} and take $k\geq0$ and $v=u+kt$ as in Definition~\ref{def monge general}. Suppose that $\psi=\psi_1+\psi_2\in\underline\C$ touches $u$ from above at $z_0=(x_0,t_0)\in\X_T$. Let us denote
\[
  p_1=|\nabla\psi_1|(z_0),\qquad
  p_2=|\nabla\psi_2|^*(z_0),\qquad \alpha=\partial_t\psi(z_0).
\]
Since $u$ is a Monge subsolution, we have $|D_L^-v|(z_0)\leq f(z_0)+k$. Thus, to prove
\eqref{slope_sub_gen}, it suffices to show that
\begin{equation}\label{eq:Monge-test-lower}
  |D_L^-v|(z_0)\geq k+\alpha+H(x_0,p_1-p_2).
\end{equation}
Indeed, for $(y,t_0-h)$ sufficiently close to $z_0$ with $h>0$, we have
\[
  \frac{v(x_0,t_0)-v(y,t_0-h)}{h} \geq k+\frac{\psi(x_0,t_0)-\psi(y,t_0-h)}{h}.
\]
Taking $y=x_0$ and letting $h\to0^+$, we obtain from \eqref{eq DL-slope} and $L(x_0,0)=0$ that
$|D_L^-v|(z_0)\geq k+\alpha$. This proves \eqref{eq:Monge-test-lower} if $p_1\leq p_2$, since
$H(x_0,p_1-p_2)=H(x_0,0)=0$ in this case.

Suppose now that $p_1>p_2$. Since $|\nabla^-\psi_1|(z_0)=p_1>0$, there exists a sequence $y_j\to x_0$ with $r_j=d(x_0,y_j)>0$ such that
\[
  \frac{\psi_1(x_0,t_0)-\psi_1(y_j,t_0)}{r_j}\ \to\ p_1.
\]
In view of $|\nabla\psi_2|(z_0)\leq p_2$, we thus have
\[
  \liminf_{j\to\infty} \frac{\psi(x_0,t_0)-\psi(y_j,t_0)}{r_j}\geq p_1-p_2.
\]
To obtain \eqref{eq:Monge-test-lower}, we will apply the Legendre transform formula \eqref{eq:Fenchel-duality}. For any $q>0$ with
$L(x_0,q)<\infty$, take $h_j=r_j/q$, so that $\frac{d(x_0,y_j)}{h_j}=q$. Since $u-\psi$ attains a local maximum at $z_0$, we obtain for all sufficiently large $j$
\[
    \frac{v(x_0,t_0)-v(y_j,t_0-h_j)}{h_j}
    \geq k+q\frac{\psi(x_0,t_0)-\psi(y_j,t_0)}{r_j}+\frac{\psi(y_j,t_0)-\psi(y_j,t_0-h_j)}{h_j}.
\]
By the continuity of $\partial_t\psi$, the last quotient converges to $\alpha$ as $j\to\infty$. Subtracting $L(x_0,q)$ from both sides and passing to the upper limit, we deduce
from \eqref{eq DL-slope} that
\[
  |D_L^-v|(z_0) \geq k+\alpha+q(p_1-p_2)-L(x_0,q).
\]
The same inequality holds for $q=0$ by the estimate at $y=x_0$. Taking the supremum over $q\geq0$ and using \eqref{eq:Fenchel-duality}, we obtain \eqref{eq:Monge-test-lower}. Since $|D_L^-v|(z_0)\leq f(z_0)+k$, we conclude that
\[
  \alpha+H(x_0,p_1-p_2)\leq f(z_0),
\]
as required in \eqref{slope_sub_gen}.
\end{proof}

It remains to derive suboptimality along Lipschitz curves from the slope-based subsolution property. To this end, we will apply the upper estimate in Proposition~\ref{prop:frozen-estimates}
along a given curve and integrate the resulting differential inequality over the whole interval.

\begin{prop}[From slope-based subsolutions to suboptimality]
\label{prop:sub-slope-curve}
Let $(\X,d)$ be a complete geodesic space and let $T>0$. Suppose that $H$ satisfies either \emph{(E)} or \emph{(S)} and that $f\in C(\X_T)$ is bounded below and locally uniformly
continuous. Let $u\in S(\X_T)$ be a bounded slope-based subsolution of \eqref{eq:radial-HJ}. Then, for every $z=(x,t)\in\X_T$, every $0<\tau<t$ and every Lipschitz curve
$\gamma\colon[0,\tau]\to\X$ with $\gamma(0)=x$, we have
\begin{equation}\label{eq:sub-all-curves}
  u(x,t)\leq u(\gamma(s),t-s)+A_z(\gamma;s), \qquad 0\leq s\leq\tau.
\end{equation}
In particular, $u$ is a local curve-based subsolution of \eqref{eq:radial-HJ}.
\end{prop}

\begin{proof}
Fix $z$, $\tau$ and $\gamma$ as above and let $0<\ell\leq\tau$. To prove \eqref{eq:sub-all-curves} at $s=\ell$, we may assume that $A_z(\gamma;\ell)<\infty$. Let us set
\[
  w(s):=u(\gamma(s),t-s),\qquad 0\leq s\leq\ell.
\]
Since $u$ is locally Lipschitz and the Lipschitz curve $s\mapsto(\gamma(s),t-s)$ has compact image, $w$ is Lipschitz on $[0,\ell]$. Moreover, for almost every $s\in(0,\ell)$, both $w'(s)$ and $|\gamma'|(s)$ exist and $L(\gamma(s),|\gamma'|(s))<\infty$. Fix such an $s$ and write
$x_s=\gamma(s)$, $q_s=|\gamma'|(s)$ and $t_s=t-s$.

By the definition of the metric speed, we have
\[
  q_h:=\frac{d(x_s,\gamma(s+h))}{h}\ \to\ q_s \qquad\text{as }h\to0^+.
\]
In the eikonal case, however, the convergence of $q_h$ to $q_s$ does not guarantee that $L(x_s,q_h)$ is finite, even if $L(x_s,q_s)<\infty$. To overcome this difficulty, we argue as
in the proof of Proposition~\ref{prop:sub-curve-Monge} and slightly modify the endpoint $\gamma(s+h)$ if necessary. More precisely, we choose $y_h$ on a geodesic joining $x_s$
to $\gamma(s+h)$ such that
\[
  d(x_s,y_h)=h\min\{q_h,q_s\}.
\]
It follows that
\[
  d(y_h,\gamma(s+h))=h(q_h-q_s)_+=o(h) \qquad\text{as }h\to0^+.
\]
Hence, by the local Lipschitz continuity of $u$ and the monotonicity of $L(x_s,\cdot)$, we obtain
\begin{equation}\label{eq:sub-curve-increment}
  \frac{u(x_s,t_s)-u(y_h,t_s-h)}{h}\ \to\ -w'(s),\qquad
  L\left(x_s,\frac{d(x_s,y_h)}{h}\right)\leq L(x_s,q_s).
\end{equation}

Using $y_h$ in the infimum defining $K_h[u](x_s,t_s)$, we deduce from \eqref{eq:sub-curve-increment} and Proposition~\ref{prop:frozen-estimates}\textup{(i)} that
\[
    \frac{u(x_s,t_s)-u(y_h,t_s-h)}{h}-L(x_s,q_s)\leq\frac{u(x_s,t_s)-K_h[u](x_s,t_s)}{h}\leq f(x_s,t_s)+\omega(h)
\]
for all sufficiently small $h>0$. Letting $h\to0^+$ and using \eqref{eq:sub-curve-increment} again, we obtain
\begin{equation}\label{eq:curve-differential-inequality}
  -w'(s)\leq L(\gamma(s),|\gamma'|(s))+f(\gamma(s),t-s)
  \qquad\text{for a.e. }s\in(0,\ell).
\end{equation}
Integrating \eqref{eq:curve-differential-inequality} over $(0,\ell)$, we conclude that
\[
  u(x,t)-u(\gamma(\ell),t-\ell)\leq A_z(\gamma;\ell).
\]
Since $\ell\in(0,\tau]$ is arbitrary and equality holds at $s=0$, this proves \eqref{eq:sub-all-curves}.
\end{proof}

\begin{rmk}\label{rmk:Monge-suboptimality}
The conclusion of Proposition~\ref{prop:sub-slope-curve} also holds for every Monge subsolution $u\in S(\X_T)$ without any boundedness assumption on $u$. Indeed, taking $k\geq0$ and $v=u+kt$ as in Definition~\ref{def monge general}, we have
\[
  |D_L^-u|(x,t)=|D_L^-v|(x,t)-k\leq f(x,t) \qquad\text{for all }(x,t)\in\X_T.
\]
With the notation in the proof of Proposition~\ref{prop:sub-slope-curve}, we may therefore use
the points $(y_h,t_s-h)$ directly in \eqref{eq DL-slope}. It follows from \eqref{eq:sub-curve-increment} that
\[
  -w'(s)-L(x_s,q_s) \leq |D_L^-u|(x_s,t_s)\leq f(x_s,t_s).
\]
We thus obtain \eqref{eq:curve-differential-inequality}, and the conclusion follows by the same argument.
\end{rmk}

Propositions~\ref{prop:sub-curve-Monge}, \ref{prop:sub-Monge-slope}
and~\ref{prop:sub-slope-curve} establish the equivalence of the
three notions of subsolution in Theorem~\ref{thm:intro-main-equivalence}.


\section{Equivalence of supersolutions}\label{sec:optimality}

We now turn to the equivalence of the three notions of
supersolution. As in Section~\ref{sec:equivalence}, we first pass
from the local curve-based formulation to the Monge formulation
and then to the slope-based formulation. The main difference
between subsolutions and supersolutions arises in the last
implication. In Proposition~\ref{prop:sub-slope-curve} we could
start with an arbitrary Lipschitz curve. Here, for each
$\varepsilon>0$, we need to find a single curve along which
\eqref{eq:superoptimality} holds at every time in an interval
independent of $\varepsilon$.


\subsection{From local curve-based to slope-based supersolutions}
\label{subsec:super-curve-slope}

We first derive the Monge supersolution inequality from
superoptimality. To achieve this, we compare the integral cost along
a curve in Definition~\ref{def:curve-based-solutions} with the
cost of joining its endpoints by a geodesic, keeping the spatial
argument of $L$ fixed at the initial point. In the superlinear
case, we adapt the argument in \cite{LW}. In the eikonal case,
we may have to modify the endpoint of the curve, as in the
proof of Proposition~\ref{prop:sub-curve-Monge}.

\begin{prop}[From superoptimality to Monge supersolutions]
\label{prop:super-curve-Monge}
Let $(\X,d)$ be a complete geodesic space and let $T>0$.
Suppose that $H$ satisfies either \emph{(E)} or \emph{(S)}
and that $f\in C(\X_T)$ is bounded below and locally uniformly
continuous. Then every local curve-based supersolution
$u\in S(\X_T)$ of \eqref{eq:radial-HJ} is a Monge supersolution
of \eqref{eq:radial-HJ}.
\end{prop}

\begin{proof}
Let $u$ be a local curve-based supersolution of \eqref{eq:radial-HJ} in $S(\X_T)$.
We take $k\geq0$ such that $u\in S_k(\X_T)$ and $f_k=f+k\geq0$,
and set $v=u+kt$. Fix $z=(x_0,t_0)\in\X_T$. In view of
\eqref{eq DL-slope}, to prove that $|D_L^-v|(x_0,t_0)\geq f_k(x_0,t_0)$,
it suffices to find points $\xi_h\to x_0$ as $h\to0^+$ such that
\begin{equation}\label{eq:super-endpoint}
  \frac{v(x_0,t_0)-v(\xi_h,t_0-h)}{h}
  -L\left(x_0,\frac{d(x_0,\xi_h)}{h}\right)
  \geq f_k(x_0,t_0)-o(1).
\end{equation}

Let $c\geq1$ and $\tau_0\in(0,t_0)$ be as in
Definition~\ref{def:curve-based-solutions}. We choose $0<r<\min\{t_0,T-t_0\}$ small enough that $v$ is $\lambda$-Lipschitz for some $\lambda>0$ on
$Q:=B_r(x_0)\times(t_0-r,t_0+r)\subset\X_T$ and denote by $\sigma$
a modulus of continuity of $f_k$ on $Q$. For each
$0<h<\min\{\tau_0,r/c\}$, we take a curve
$\gamma_h\in\Gamma_{x_0}^c(\tau_0)$ satisfying
\eqref{eq:superoptimality} with $\varepsilon=h^2$ and write
$y_h=\gamma_h(h)$. Since
$\bar d((\gamma_h(s),t_0-s),z)\leq ch$ for $0\leq s\leq h$,
we obtain
\begin{equation}\label{eq:super-curve-shift}
  \begin{aligned}
    \frac{v(x_0,t_0)-v(y_h,t_0-h)}{h}
    &\geq \frac{A_z(\gamma_h;h)}{h}+k-h\\
    &\geq \frac1h\int_0^h L(\gamma_h(s),|\gamma_h'|(s))\,ds
          +f_k(x_0,t_0)-\sigma(ch)-h.
  \end{aligned}
\end{equation}
In particular, the integral on the right-hand side is finite.

Suppose first that (S) holds. By
Remark~\ref{rmk:L-regularity}, $L$ admits a modulus of continuity
$\rho_c$ on $B_r(x_0)\times[0,c]$. Since $L(x_0,\cdot)$ is
nondecreasing and convex, it follows from Jensen's inequality that
\[
  \begin{aligned}
    L\left(x_0,\frac{d(x_0,y_h)}h\right)
    &\leq L\left(x_0,\frac1h\int_0^h|\gamma_h'|(s)\,ds\right)\leq \frac1h\int_0^h L(x_0,|\gamma_h'|(s))\,ds\\
    &\leq \frac1h\int_0^h L(\gamma_h(s),|\gamma_h'|(s))\,ds
            +\rho_c(ch).
  \end{aligned}
\]
Combining this estimate with \eqref{eq:super-curve-shift}, we obtain
\begin{equation}\label{eq:optimality-super-verification}
  \frac{v(x_0,t_0)-v(y_h,t_0-h)}h-L\left(x_0,\frac{d(x_0,y_h)}h\right)
  \geq f_k(x_0,t_0)-\sigma(ch)-\rho_c(ch)-h.
\end{equation}
Thus, \eqref{eq:optimality-super-verification} yields
\eqref{eq:super-endpoint} with $\xi_h=y_h$.

In case (E), the endpoint $y_h$ may lie outside the ball
$\{y\in\X:d(x_0,y)\leq a(x_0)h\}$ even when equality holds in
\eqref{eq:superoptimality} with zero error. For instance, the
curve $\gamma(s)=1/(1-s)$ in
Example~\ref{ex:full-time-superoptimality} satisfies
\[
  d(1,\gamma(h))-a(1)h=\frac{h^2}{1-h}>0,
  \qquad 0<h\leq\frac12.
\]
We claim that the distance from $y_h$ to this ball is always
$o(h)$.

Indeed, by \eqref{eq:eikonal-L} and the finiteness of the integral
in \eqref{eq:super-curve-shift}, we have
$|\gamma_h'|(s)\leq a(\gamma_h(s))$ for almost every $s\in(0,h)$.
Denoting by $\rho_a$ a modulus of continuity of $a$ on $B_r(x_0)$,
we deduce that
\[
  d(x_0,y_h)\leq\int_0^h a(\gamma_h(s))\,ds
  \leq h\bigl(a(x_0)+\rho_a(ch)\bigr).
\]
We may therefore choose $\xi_h$ on a geodesic joining $x_0$ to $y_h$
such that
\[
  d(x_0,\xi_h)=\min\{d(x_0,y_h),a(x_0)h\},\qquad
  d(\xi_h,y_h)\leq h\rho_a(ch).
\]
Since $L(x_0,d(x_0,\xi_h)/h)=0$, the Lipschitz continuity of $v$
and \eqref{eq:super-curve-shift} yield
\[ \begin{aligned}
    \frac{v(x_0,t_0)-v(\xi_h,t_0-h)}h
    &\geq\frac{v(x_0,t_0)-v(y_h,t_0-h)}h-\lambda\rho_a(ch)\\ 
    &\geq f_k(x_0,t_0)-\sigma(ch)-\lambda\rho_a(ch)-h.
\end{aligned}
\]
This proves \eqref{eq:super-endpoint} also in case (E).
In both cases $d(x_0,\xi_h)\leq ch$, and the conclusion follows
by letting $h\to0^+$ in \eqref{eq:super-endpoint}.
\end{proof}

We next show that every Monge supersolution is a slope-based
supersolution. In this case, we estimate $|D_L^-v|$ from above
at a point where a test function touches $u$ from below.
As in Proposition~\ref{prop:sub-Monge-slope}, it suffices
to assume that $f$ is continuous and bounded below.

\begin{prop}[From Monge to slope-based supersolutions]
\label{prop:super-Monge-slope}
Let $(\X,d)$ be a complete geodesic space and let $T>0$.
Suppose that $H$ satisfies either \emph{(E)} or \emph{(S)}
and that $f\in C(\X_T)$ is bounded below. Then every Monge
supersolution of \eqref{eq:radial-HJ} is a slope-based
supersolution of \eqref{eq:radial-HJ}.
\end{prop}

\begin{proof}
Let $u$ be a Monge supersolution of \eqref{eq:radial-HJ} and take $k\geq0$ and $v=u+kt$
as in Definition~\ref{def monge general}. Suppose that
$\psi=\psi_1+\psi_2\in\overline\C$ touches $u$ from below at
$z_0=(x_0,t_0)\in\X_T$. We write
\[
  p_1=|\nabla\psi_1|(z_0),\qquad p_2=|\nabla\psi_2|^*(z_0),
  \qquad \alpha=\partial_t\psi(z_0).
\]
Since $|D_L^-v|(z_0)\geq f(z_0)+k$, it suffices to show that
\begin{equation}\label{eq:localized-test-upper}
  |D_L^-v|(z_0)\leq k+\alpha+H(x_0,p_1+p_2).
\end{equation}

Fix $\varepsilon>0$. By the minimum property of $u-\psi$,
the definitions of $p_1,p_2$ and the continuity of
$\partial_t\psi$, we have
\[
  \begin{aligned}
    u(x_0,t_0)-u(y,t_0-h) &\leq\psi(x_0,t_0)-\psi(y,t_0)+\psi(y,t_0)-\psi(y,t_0-h)\\
    &\leq(p_1+p_2+2\varepsilon)d(x_0,y)+(\alpha+\varepsilon)h
  \end{aligned}
\]
whenever $(y,t_0-h)$ is sufficiently close to $z_0$ and $h>0$. Writing $q_h=d(x_0,y)/h$, we deduce from \eqref{eq:Fenchel-duality} that
\begin{equation}\label{eq: super1}
  \begin{aligned}
    \frac{v(x_0,t_0)-v(y,t_0-h)}h-L(x_0,q_h)
    &\leq k+\alpha+\varepsilon+q_h(p_1+p_2+2\varepsilon)-L(x_0,q_h)\\
    &\leq k+\alpha+\varepsilon+H(x_0,p_1+p_2+2\varepsilon).
  \end{aligned}
\end{equation}
The last bound is independent of $q_h$. Taking the upper limit as $y\to x_0$ and $h\to0^+$ in \eqref{eq: super1} and then letting $\varepsilon\to0^+$, we obtain \eqref{eq:localized-test-upper}
by the continuity of $H(x_0,\cdot)$.
\end{proof}


\subsection{Superoptimality for slope-based supersolutions}
\label{subsec:superoptimality}

The first step in proving superoptimality for slope-based supersolutions is to obtain a lower estimate for $u(x,t)$ in terms of the integral cost along short admissible curves. We shall derive such an estimate from
Proposition~\ref{prop:frozen-estimates}, keeping both the speed bound and the error estimate locally uniform.

\begin{lem}\label{lem:local-one-step-action}
Let $(\X,d)$ be a complete geodesic space and let $T>0$. Suppose that $H$ satisfies either \emph{(E)} or \emph{(S)} and that $f\in C(\X_T)$ is bounded below and locally uniformly continuous. Let $u\in S(\X_T)$ be a bounded slope-based supersolution of \eqref{eq:radial-HJ}. For every $(x_0,t_0)\in\X_T$, there exist $r>0$, $c\geq1$, $0<h_0<t_0-r$ and a modulus of continuity $\omega$ such that
\[
  Q':=B_r(x_0)\times(t_0-r,t_0+r)\subset\X_T
\]
and
\begin{equation}\label{eq:one-step-action}
  u(x,t)\geq\inf_{\gamma\in\mathcal A_x^c(h)}
  \left\{u(\gamma(h),t-h)+A_z(\gamma;h)\right\}-h\omega(h)
\end{equation}
for all $z=(x,t)\in Q'$ and $0<h<h_0$. The same estimate holds with $\mathcal A_x^c(h)$ replaced by $\Gamma_x^c(h)$.
\end{lem}

\begin{proof}
Fix $(x_0,t_0)\in\X_T$. By Proposition~\ref{prop:frozen-estimates} and \eqref{eq:operator-Lambda-localization} in its proof, we may choose $r>0$, $c\geq1$, $0<h_0<t_0-r$ and a modulus of continuity $\omega_0$ such that
\begin{equation}\label{eq:one-step-frozen}
  \begin{aligned}
  u(x,t)&\geq K_h[u](x,t)+hf(x,t)-h\omega_0(h),\\
  K_h[u](x,t)&=\inf_{d(x,y)\leq ch}
  \left\{u(y,t-h)+hL\left(x,\frac{d(x,y)}{h}\right)\right\}
  \end{aligned}
\end{equation}
for every $z=(x,t)\in Q'$ and $0<h<h_0$. We take $r$ small enough that $u$ is $\lambda$-Lipschitz on
\[
  Q:=B_{2r}(x_0)\times[t_0-2r,t_0+2r]\subset\X_T
\]
and denote by $\sigma$ a modulus of continuity of $f$ on $Q$. Decreasing $h_0$ if necessary, we may assume that $ch_0<r$. Fix $z=(x,t)\in Q'$ and $0<h<h_0$. Then, for every
$\gamma\in\Gamma_x^c(h)$, we have
\[
  \bar d\bigl((\gamma(s),t-s),(x_0,t_0)\bigr)
  \leq cs+\bar d\bigl(z,(x_0,t_0)\bigr)<2r,
  \qquad 0\leq s\leq h.
\]

For each $y\in\X$ with $d(x,y)\leq ch$ and $L(x,q)<\infty$,
where $q=d(x,y)/h$, we construct an admissible curve as in
the proof of Proposition~\ref{prop:sub-curve-Monge}.

Suppose first that (S) holds. A geodesic $\gamma$ joining $x$ to $y$ in time $h$ at constant speed $q$ belongs to $\mathcal A_x^c(h)$ by Remark~\ref{rmk:L-regularity}. Denoting by $\rho_c$ a modulus of continuity of $L$ on $B_{2r}(x_0)\times[0,c]$, we obtain as in
\eqref{eq:geodesic-action-bound} that
\begin{equation}\label{eq:one-step-admissible-S}
    u(\gamma(h),t-h)+A_z(\gamma;h) \leq u(y,t-h)+hL(x,q)+hf(x,t)+h\bigl(\rho_c(ch)+\sigma(ch)\bigr).
\end{equation}

In case (E), we have $q\leq a(x)$ and $L(x,q)=0$ by \eqref{eq:eikonal-L}. Let $\rho_a$ be a modulus of continuity of $a$ on $B_{2r}(x_0)$. As in \eqref{eq:sub-shortened-endpoint} and \eqref{eq:sub-shortened-speed}, we shorten the geodesic if necessary to obtain a curve $\gamma\in\mathcal A_x^c(h)$ satisfying
\[
  d(\gamma(h),y)\leq h\rho_a(ch),\qquad
  L(\gamma(s),|\gamma'|(s))=0\quad\text{for a.e. }s\in(0,h).
\]
By the Lipschitz continuity of $u$ on $Q$, we thus have
\begin{equation}\label{eq:one-step-admissible-E}
    u(\gamma(h),t-h)+A_z(\gamma;h)
    \leq u(y,t-h)+hf(x,t)+h\bigl(\lambda\rho_a(ch)+\sigma(ch)\bigr).
\end{equation}

In either case, the left-hand side is bounded below by the infimum in \eqref{eq:one-step-action}. Taking the infimum over $y$ on the right-hand side of \eqref{eq:one-step-admissible-S} or \eqref{eq:one-step-admissible-E} and using \eqref{eq:one-step-frozen}, we obtain \eqref{eq:one-step-action} with
\[
  \omega(h)=\omega_0(h)+\sigma(ch)+
  \begin{cases}
    \lambda\rho_a(ch) & \text{in case (E)},\\
    \rho_c(ch) & \text{in case (S)}.
  \end{cases}
\]
The last assertion follows from $\mathcal A_x^c(h)\subset\Gamma_x^c(h)$.
\end{proof}

Observe that the admissible curve chosen to approximate the infimum in \eqref{eq:one-step-action} may depend on $h$. To establish superoptimality, however, we need to find a single curve along which \eqref{eq:superoptimality} holds for all
sufficiently small $h$. We shall see that such a curve can be obtained by joining finitely many admissible curves. The fact
that the resulting curve is itself admissible will also be used in the proof of
Proposition~\ref{prop:curve-class-equivalence}.

\begin{prop}[From slope-based supersolutions to superoptimality]
\label{prop:super-slope-curve}
Let $(\X,d)$ be a complete geodesic space and let $T>0$. Suppose that $H$ satisfies either \emph{(E)} or \emph{(S)} and that $f\in C(\X_T)$ is bounded below and locally uniformly
continuous. Let $u\in S(\X_T)$ be a bounded slope-based supersolution of \eqref{eq:radial-HJ}. For every $z=(x,t)\in\X_T$, there exist $c\geq1$ and $\tau_0\in(0,t)$ such that, for each $\varepsilon>0$, there is a curve $\gamma_\varepsilon\in\mathcal A_x^c(\tau_0)$ satisfying
\begin{equation}\label{eq:super-all-times}
  u(x,t)\geq u(\gamma_\varepsilon(s),t-s)
  +A_z(\gamma_\varepsilon;s)-\varepsilon, \qquad 0\leq s\leq\tau_0.
\end{equation}
In particular, $u$ is a local curve-based supersolution of \eqref{eq:radial-HJ}.
\end{prop}

\begin{proof}
\textit{Step 1.}
Fix $z=(x,t)\in\X_T$ and let $Q'$, $h_0$, $c$ and $\omega$ be
as in Lemma~\ref{lem:local-one-step-action} with $(x_0,t_0)=z$.
By the local Lipschitz continuity of $u$ and the continuity
of $f$, we may take $\delta>0$ sufficiently small so that
\[
  Q'':=B_\delta(x)\times(t-\delta,t+\delta)\subset Q',
  \qquad \operatorname{Lip}(u|_{Q''})\leq\lambda,\qquad
  |f|\leq M\quad\text{on }Q''
\]
for some $\lambda,M>0$. In case (S), let $M_L$ be an upper bound for $L$ on $B_\delta(x)\times[0,c]$ as in Remark~\ref{rmk:L-regularity}. In case (E), we take $M_L=0$, since \eqref{eq:eikonal-L} implies that $L$ vanishes almost everywhere along every admissible curve.

We fix $0<\tau_0<\min\{t,\delta/c\}$. Then, for every
$\gamma\in\Gamma_x^c(\tau_0)$, we have
\[
  \bar d\bigl((\gamma(s),t-s),z\bigr)
  \leq cs\leq c\tau_0<\delta,
  \qquad 0\leq s\leq\tau_0.
\]
In particular, we may apply \eqref{eq:one-step-action} at
every point $(\gamma(s),t-s)$ along the curve with the same
constants $c$, $h_0$ and modulus of continuity $\omega$.

\medskip
\noindent
\textit{Step 2.} Let $\varepsilon>0$. We divide $[0,\tau_0]$ into $N$ equal
subintervals of length $h=\tau_0/N$, where $N$ is taken
sufficiently large so that
\begin{equation}\label{eq:super-mesh}
  h<h_0,\qquad
  \tau_0\bigl(\omega(h)+h\bigr)\leq\frac{\varepsilon}{2},
  \qquad
  (\lambda c+M_L+M)h\leq\frac{\varepsilon}{2}.
\end{equation}
The last two bounds will be used to estimate the error at the
division points and the variation within each subinterval,
respectively.

We now construct the desired curve successively on each
subinterval of $[0,\tau_0]$. Starting with $x_0=x$, suppose
that $x_i$ has been chosen so that $d(x_i,x)\leq cih$ for
some $0\leq i<N$. Let $z_i=(x_i,t-ih)$. Then, for every
$\gamma\in\mathcal A_{x_i}^c(h)$, we have
\[
  \bar d\bigl((\gamma(s),t-ih-s),z\bigr)
  \leq c(ih+s)\leq c\tau_0<\delta,
  \qquad 0\leq s\leq h.
\]
In particular, $z_i\in Q''$ and the infimum in
\eqref{eq:one-step-action} at $z_i$ is finite, since $u$ and $f$ are bounded on $Q''$, $L\geq0$ and the constant curve is admissible. Therefore, we may choose $\gamma_i\in\mathcal A_{x_i}^c(h)$
such that the corresponding value is within $h^2$ of this
infimum. Setting $x_{i+1}=\gamma_i(h)$, we deduce from
\eqref{eq:one-step-action} that
\begin{equation}\label{eq:superoptimal-step_j}
  u(x_{i+1},t-(i+1)h)+A_{z_i}(\gamma_i;h)
  \leq u(x_i,t-ih)+h\omega(h)+h^2.
\end{equation}
Moreover, since
\[
  d(x_{i+1},x)
  \leq d(x_{i+1},x_i)+d(x_i,x)
  \leq ch+cih=c(i+1)h,
\]
we can continue the construction up to $i=N-1$. Joining the curves $\gamma_i$, we define
\[
  \gamma(ih+s):=\gamma_i(s),
  \qquad 0\leq s\leq h,\quad i=0,\ldots,N-1.
\]
By combining the partitions associated with $\gamma_i$
in Definition~\ref{def:admissible-curves}, we see that
$\gamma\in\mathcal A_x^c(\tau_0)$.

\medskip
\noindent
\textit{Step 3.} To verify \eqref{eq:super-all-times} along $\gamma$, let us set
\begin{equation}\label{eq:accumulated-action}
  J(s):=u(\gamma(s),t-s)+A_z(\gamma;s),
  \qquad 0\leq s\leq\tau_0.
\end{equation}
We first estimate $J$ at the division points. By the
construction of $\gamma$ and \eqref{eq:integral-cost},
we have
\[
  A_z(\gamma;ih+s)
  =A_z(\gamma;ih)+A_{z_i}(\gamma_i;s),
  \qquad 0\leq s\leq h,\quad i=0,\ldots,N-1.
\]
In particular, taking $s=h$ and using
\eqref{eq:superoptimal-step_j}, we obtain
\[
  J((i+1)h)-J(ih)\leq h\omega(h)+h^2.
\]
Summing these inequalities and recalling that $J(0)=u(x,t)$,
we deduce from \eqref{eq:super-mesh} that
\begin{equation}\label{eq:superoptimal-grid}
  J(jh)\leq u(x,t)+jh\bigl(\omega(h)+h\bigr)
  \leq u(x,t)+\frac{\varepsilon}{2},
  \qquad j=0,\ldots,N.
\end{equation}

It remains to estimate the variation of $J$ between two
consecutive division points. For $jh\leq s\leq(j+1)h$
with $0\leq j<N$, by the Lipschitz continuity of $u$ on
$Q''$ and the bounds on $L$ and $f$ along $\gamma$ from Step~1, we have
\[
  \begin{aligned}
    J(s)-J(jh)
    &\leq \lambda\max\{d(\gamma(s),\gamma(jh)),s-jh\}
       +(M_L+M)(s-jh)\\
    &\leq(\lambda c+M_L+M)(s-jh)\leq(\lambda c+M_L+M)h
    \leq\frac{\varepsilon}{2},
  \end{aligned}
\]
where we have used \eqref{eq:super-mesh} in the last inequality.
Combining this with \eqref{eq:superoptimal-grid}, we obtain
\[
  J(s)\leq u(x,t)+\varepsilon,
  \qquad 0\leq s\leq\tau_0.
\]
In view of \eqref{eq:accumulated-action}, we conclude that
$\gamma_\varepsilon=\gamma$ satisfies \eqref{eq:super-all-times}.
\end{proof}


\subsection{Proof of the main theorem}
\label{subsec:main-proof}

We can now complete the proof of Theorem~\ref{thm:intro-main-equivalence} by combining the results
of Section~\ref{sec:equivalence} and Subsections~\ref{subsec:super-curve-slope} and \ref{subsec:superoptimality}.

\begin{proof}[Proof of Theorem~\ref{thm:intro-main-equivalence}]
Since $\mathcal A_x^c(h)\subset\Gamma_x^c(h)$, every local curve-based subsolution satisfies the hypothesis of Proposition~\ref{prop:sub-curve-Monge}. Combining this proposition with Propositions~\ref{prop:sub-Monge-slope} and \ref{prop:sub-slope-curve}, we obtain
\[
  \mathrm{(i)}\ \Longrightarrow\ \mathrm{(ii)}\
  \Longrightarrow\ \mathrm{(iii)}\ \Longrightarrow\ \mathrm{(i)}
\]
for subsolutions. For supersolutions, the first two implications follow from Propositions~\ref{prop:super-curve-Monge} and \ref{prop:super-Monge-slope}, respectively. The last one follows from Proposition~\ref{prop:super-slope-curve}, since the curve obtained there belongs to $\mathcal A_x^c(\tau_0)$ and hence to $\Gamma_x^c(\tau_0)$. The equivalence for solutions follows by combining the two results.
\end{proof}

\begin{rmk}\label{rmk:main-boundedness}
The boundedness assumption on $u$ in Theorem~\ref{thm:intro-main-equivalence} can be weakened. In case (E), the equivalence holds for every $u\in S(\X_T)$. In case (S), it suffices to assume that
$u\in S(\X_T)$ is bounded below.

Indeed, the only global bound on $u$ needed in the proof is the lower bound in case (S) when we apply Lemma~\ref{lem:local} to $v=u+kt$ in Propositions~\ref{prop:sub-curve-Monge} and \ref{prop:frozen-estimates}. In case (E), the restriction on the infimum in $K_h[v](x,t)$ follows directly from \eqref{eq:eikonal-K}. In both cases, once \eqref{eq:local} is available, the comparison in Proposition~\ref{prop:frozen-estimates} only requires the values of $u$ in a cylinder on which it is Lipschitz. In particular, the extension $g_h$ in Step~2 of its proof is bounded. Similarly, the choice of $\tau_0$ in Proposition~\ref{prop:super-slope-curve} ensures that all the curves used in the construction stay in such a cylinder.
\end{rmk}

Recall that in Proposition~\ref{prop:sub-curve-Monge} we only assumed suboptimality along admissible curves, while the curve obtained in Proposition~\ref{prop:super-slope-curve} is itself
admissible. These two observations enable us to prove the equivalence asserted in Subsection~\ref{subsec:curve-based-solutions}.

\begin{proof}[Proof of Proposition~\ref{prop:curve-class-equivalence}]
Suppose that \textup{(i)} holds with $\mathcal B=\mathcal A$. By Propositions~\ref{prop:sub-curve-Monge} and \ref{prop:sub-Monge-slope}, $u$ is a Monge subsolution and hence a slope-based subsolution. Proposition~\ref{prop:sub-slope-curve} then yields \eqref{eq:sub-all-curves} along every Lipschitz curve. In particular, \textup{(i)} holds with $\mathcal B=\Gamma$.

Suppose next that \textup{(ii)} holds with $\mathcal B=\Gamma$. Then $u$ is a local curve-based supersolution and hence a slope-based supersolution by Theorem~\ref{thm:intro-main-equivalence}. Since the curve in Proposition~\ref{prop:super-slope-curve} is admissible, \textup{(ii)} holds with $\mathcal B=\mathcal A$. The converse in each case follows from the inclusion $\mathcal A_x^c(\tau)\subset\Gamma_x^c(\tau)$.
\end{proof}

For a bounded Monge solution $u$ of \eqref{eq:radial-HJ}, it follows from \eqref{eq:DL-Monge-operator} and the identity
$K_h[v](x,t)=K_h[u](x,t)+k(t-h)$ for $v=u+kt$ that
\[
  \limsup_{h\to0^+}\frac{u(x,t)-K_h[u](x,t)}h=f(x,t).
\]
An immediate consequence of the equivalence with slope-based solutions is that the limit in fact exists and the convergence is uniform in a neighborhood of each point.

\begin{cor}\label{cor:uniform-action}
Let $(\X,d)$ be a complete geodesic space and let $T>0$.
Suppose that $H$ satisfies either \emph{(E)} or \emph{(S)}
and that $f\in C(\X_T)$ is bounded below and locally uniformly
continuous. Let $u\in S(\X_T)$ be a bounded Monge solution
of \eqref{eq:radial-HJ}. Then, for every $(x_0,t_0)\in\X_T$,
there exist $r>0$, $0<h_0<t_0-r$ and a modulus of continuity
$\omega$ such that
\[
  Q':=B_r(x_0)\times(t_0-r,t_0+r)\subset\X_T
\]
and
\begin{equation}\label{eq:uniform-action-limit}
  \left|\frac{u(x,t)-K_h[u](x,t)}{h}-f(x,t)\right|
  \leq\omega(h)
\end{equation}
for all $(x,t)\in Q'$ and $0<h<h_0$.
For a bounded Monge subsolution or supersolution, the
corresponding one-sided estimate
\eqref{eq:comparison-action-upper} or
\eqref{eq:comparison-action-lower}, respectively, holds
on such a cylinder.
\end{cor}

\begin{proof}
By Theorem~\ref{thm:intro-main-equivalence}, we may apply Proposition~\ref{prop:frozen-estimates} to a bounded Monge subsolution or supersolution to obtain the corresponding one-sided estimate. For a solution, both estimates hold with the same $h_0$ and $\omega$ on $Q'$, which yields \eqref{eq:uniform-action-limit}.
\end{proof}


\subsection{The dynamic programming principle}
\label{subsec:dynamic-programming}

We finally discuss the dynamic programming principle for Monge solutions. Given a point $(x,t)\in\X_T$, we would like to express $u(x,t)$ in terms of the values of $u$ at an earlier time $t-\tau$. For $\tau>0$ sufficiently small, the following result is an immediate consequence of Theorem~\ref{thm:intro-main-equivalence} and
Proposition~\ref{prop:curve-class-equivalence}.

\begin{cor}[Local optimality]\label{cor:Monge-local-optimality}
Let $(\X,d)$ be a complete geodesic space and let $T>0$.
Suppose that $H$ satisfies either \emph{(E)} or \emph{(S)}
and that $f\in C(\X_T)$ is bounded below and locally uniformly
continuous. Let $u\in S(\X_T)$ be a bounded Monge solution
of \eqref{eq:radial-HJ}. Then, for every $z=(x,t)\in\X_T$,
there exist $c\geq1$ and $\tau_0\in(0,t)$ such that
\begin{equation}\label{eq:local-DPP}
  u(x,t)=\inf_{\gamma\in\Gamma_x^c(\tau)}
  \left\{u(\gamma(\tau),t-\tau)+A_z(\gamma;\tau)\right\}
\end{equation}
for all $0<\tau\leq\tau_0$.
The same formula holds with $\Gamma_x^c(\tau)$ replaced by
$\mathcal A_x^c(\tau)$.
\end{cor}

One may ask whether \eqref{eq:local-DPP} remains valid for every $0<\tau<t$. As shown in Example~\ref{ex:full-time-superoptimality}, this need not be the case even for an eikonal equation. Indeed, at
$(x,t)=(1,3)$, the curve given in that example realizes the infimum over $\Gamma_1^4(\tau)$ for every $0<\tau\leq1/2$.
For $\tau=2$, however, the infimum over $\Gamma_1^c(2)$ is at least $2$ for every $c\geq1$, while $u(1,3)=1$.

To extend \eqref{eq:local-DPP} to every $0<\tau<t$, we impose additional assumptions that enable us to choose the speed bound $c$ and the modulus of continuity $\omega$ in Lemma~\ref{lem:local-one-step-action} independently of $(x,t)\in\X_T$.

\begin{lem}\label{lem:global-one-step-action}
Let $(\X,d)$ be a complete geodesic space and $T>0$.
Assume that $f\colon\X_T\to\R$ is bounded and uniformly continuous
and that $H\colon\X\times[0,\infty)\to\R$ satisfies one of the following conditions.
\begin{itemize}
\item[\textup{(E)}] $H(x,p)=a(x)p$ for some bounded uniformly continuous $a\colon\X\to[0,\infty)$.
\item[\textup{(S)}] For each $x\in\X$, $H(x,0)=0$ and $H(x,\cdot)$
is convex and nondecreasing on $[0,\infty)$. Moreover, $H$ is
bounded and uniformly continuous on $\X\times[0,P]$ for every
$P>0$ and
\begin{equation}\label{eq:global-H-superlinearity}
  \lim_{p\to\infty}\inf_{x\in\X}\frac{H(x,p)}{p}=+\infty.
\end{equation}
\end{itemize}
Let $u\in\lip(\X_T)$ be a bounded slope-based supersolution of
\eqref{eq:radial-HJ}. Then there exist $c\geq1$ and a modulus of
continuity $\omega$ such that
\[
  u(x,t)\geq\inf_{\gamma\in\mathcal A_x^c(h)}
  \left\{u(\gamma(h),t-h)+A_z(\gamma;h)\right\}-h\omega(h)
\]
for every $z=(x,t)\in\X_T$ and every $h$ satisfying
\begin{equation}\label{eq:global-admissible-steps}
  0<h<\min\{1,t/2,(T-t)/2\}.
\end{equation}
The same estimate holds with $\mathcal A_x^c(h)$ replaced by
$\Gamma_x^c(h)$.
\end{lem}

\begin{proof}
We first verify that \eqref{eq:one-step-frozen} holds with the same $c$ and $\omega_0$ for all $z\in\X_T$ and $h$ satisfying \eqref{eq:global-admissible-steps}. Let $\lambda>0$ be a Lipschitz constant of $u$ on $\X_T$ and take
\[
  c=\max\left\{1,\sup_{x\in\X}H(x,\lambda+1)\right\}.
\]
By our assumptions $c$ is finite, and the convexity and monotonicity of $H(x,\cdot)$ imply
\eqref{eq:comparison-H-Lipschitz} on $\X$ with this choice of $c$. Moreover, taking $p=\lambda+1$ in \eqref{eq:Legendre-transform}, we obtain, for $q=d(x,y)/h>c$,
\[
  u(y,t-h)+hL(x,q) \geq u(x,t-h)+h\bigl(q-H(x,\lambda+1)\bigr)>u(x,t-h).
\]
Since $L(x,0)=0$, we conclude that
\begin{equation}\label{eq:one-step-global-localization}
  K_h[u](x,t)=\inf_{d(x,y)\leq ch} \left\{u(y,t-h)+hL\left(x,\frac{d(x,y)}{h}\right)\right\}
\end{equation}
for every $(x,t)\in\X_T$ and $0<h<t$.

To prove the lower bound for $u(x,t)$ in \eqref{eq:one-step-frozen}, we follow Steps~2--4 of the proof of Proposition~\ref{prop:frozen-estimates}. Since $u$ is globally Lipschitz, we may take $g_h=u(\cdot,t-h)$ on $\X$. Let $\sigma$ be a modulus of continuity of $f$ on $\X_T$ and let $\rho$ be a modulus of continuity of $H$ on $\X\times[0,\lambda]$. For $h$ as in
\eqref{eq:global-admissible-steps}, we take $r_h=e^{2ch}$. In view of \eqref{eq:uniform-cone-size}, we have
\[
  0<t-h+s<T,\qquad \bar d\bigl((y,t-h+s),(x,t)\bigr)\leq C_c h,
  \qquad (y,s)\in Q_{r_h}(x),
\]
where $C_c=2ce^{2c}$. Thus, arguing as in \eqref{eq:frozen-supersolution-inequality}, we see that
$u_h(y,s):=u(y,t-h+s)$ is a slope-based supersolution of
\[
  \partial_s w+H(x,|\nabla w|)=b_h,\qquad b_h:=f(x,t)-\sigma(C_c h)-\rho(C_c h)
\]
in $Q_{r_h}(x)\cap\{s>0\}$. By Proposition~\ref{prop:constant-source-solutions}, the function
$w_h(y,s):=K_s^x[g_h](y)+b_hs$ solves the same equation. As in Step~4 of the proof of
Proposition~\ref{prop:frozen-estimates}, both functions have the same uniform initial trace $g_h$ on $B_{r_h-1}(x)$. Applying Lemma~\ref{lem:local-comparison} at $(x,h)$, we obtain
\[
  u(x,t)=u_h(x,h)\geq w_h(x,h)=K_h[u](x,t)+hb_h.
\]
Together with \eqref{eq:one-step-global-localization}, this proves \eqref{eq:one-step-frozen} with
$\omega_0(h)=\sigma(C_c h)+\rho(C_c h)$.

It remains to compare the two costs as in the proof of Lemma~\ref{lem:local-one-step-action}. In case (E), we may take a modulus of continuity $\rho_a$ of $a$ on $\X$. In case (S), by \eqref{eq:global-H-superlinearity} and the uniform continuity of $H$ on $\X\times[0,P]$ for each $P>0$, the proof of Remark~\ref{rmk:L-regularity} applies with $B=\X$. Thus, $L$ admits a modulus of continuity $\rho_c$ on $\X\times[0,c]$. It follows from \eqref{eq:one-step-admissible-S} and
\eqref{eq:one-step-admissible-E} that we may use the same modulus $\omega$ in \eqref{eq:one-step-action} throughout $\X_T$. The assertion for $\Gamma_x^c(h)$ follows by inclusion.
\end{proof}

We can now apply \eqref{eq:one-step-action} successively over any given interval $[0,\tau]$ with $\tau<t$. In particular, the same speed bound can be used for all such intervals.

\begin{cor}\label{cor:Monge-global-optimality}
Let $(\X,d)$ be a complete geodesic space and $T>0$.
Assume that $f\colon\X_T\to\R$ is bounded and uniformly continuous
and that $H\colon\X\times[0,\infty)\to\R$ satisfies one of the following conditions.
\begin{itemize}
\item[\textup{(E)}] $H(x,p)=a(x)p$ for some bounded uniformly continuous $a\colon\X\to[0,\infty)$.
\item[\textup{(S)}] For each $x\in\X$, $H(x,0)=0$ and $H(x,\cdot)$
is convex and nondecreasing on $[0,\infty)$. Moreover, $H$ is
bounded and uniformly continuous on $\X\times[0,P]$ for every
$P>0$, and $H(x,p)/p\to+\infty$ as $p\to\infty$ uniformly for $x\in\X$.
\end{itemize}
Let $u\in\lip(\X_T)$ be a bounded Monge solution of \eqref{eq:radial-HJ}. Then there exists $c\geq1$ such that
\[
  u(x,t)=\inf_{\gamma\in\Gamma_x^c(\tau)}
  \left\{u(\gamma(\tau),t-\tau)+A_z(\gamma;\tau)\right\}
\]
for every $z=(x,t)\in\X_T$ and every $0<\tau<t$. The same formula holds with $\Gamma_x^c(\tau)$ replaced by $\mathcal A_x^c(\tau)$.
\end{cor}

\begin{proof}
By Proposition~\ref{prop:super-Monge-slope}, $u$ is a slope-based supersolution. Let $c$ and $\omega$ be as in Lemma~\ref{lem:global-one-step-action}. Fix $z=(x,t)\in\X_T$ and $0<\tau<t$. For $N\in\mathbb N$ sufficiently large, we have
\[
  h:=\frac{\tau}{N}<\min\{1,(t-\tau)/2,(T-t)/2\}.
\]
Thus \eqref{eq:global-admissible-steps} holds with $t$ replaced by $t-ih$ for every $i=0,\ldots,N-1$.

Applying Lemma~\ref{lem:global-one-step-action} successively as in Step~2 of the proof of Proposition~\ref{prop:super-slope-curve}, we obtain a curve $\gamma_N\in\mathcal A_x^c(\tau)$. Summing \eqref{eq:superoptimal-step_j} over $i=0,\ldots,N-1$ as in Step~3, we find that
\begin{equation}\label{eq:global-optimality-sum}
  u(\gamma_N(\tau),t-\tau)+A_z(\gamma_N;\tau)
  \leq u(x,t)+\tau\bigl(\omega(h)+h\bigr).
\end{equation}
Since $c$ is independent of $N$, it follows from \eqref{eq:global-optimality-sum} by letting $N\to\infty$ that the infimum over $\mathcal A_x^c(\tau)$ is at most $u(x,t)$. On the other hand, by Remark~\ref{rmk:Monge-suboptimality}, the infimum over $\Gamma_x^c(\tau)$ is at least $u(x,t)$. The conclusion follows from the inclusion $\mathcal A_x^c(\tau)\subset\Gamma_x^c(\tau)$.
\end{proof}

\begingroup
\setlength{\parskip}{0pt}

\endgroup

\end{document}